\documentclass{amsart}
\pdfoutput=1

\usepackage{amssymb}
\usepackage{amsthm}
\usepackage{amsfonts}
\usepackage{amsmath}
\usepackage{pmboxdraw}
\usepackage{verbatim} % for comment
\usepackage{graphicx}
\usepackage{color}
\usepackage[colorlinks=true, citecolor=blue, filecolor=black, linkcolor=black, urlcolor=black]{hyperref}
\usepackage{cite}
\usepackage[normalem]{ulem}
\usepackage{subcaption}
\usepackage{bbm}
\usepackage{bm}
\usepackage{mathtools}
\usepackage{todonotes}
\usepackage{kantlipsum}
\allowdisplaybreaks

\newcommand{\RN}[1]{%
	\textup{\uppercase\expandafter{\romannumeral#1}}%
}

\def\bp{{\bar\partial}}

\def\pa{\partial}
\def\sm{\setminus}

\def\wh{\widehat}

\def\ve{\varepsilon}

\def\C{\mathbb{C}}
\def\D{\mathbb{D}}

\def\P{\mathbb{P}}
\def\R{\mathbb{R}}

\def\T{\mathbb{T}}

\newcommand{\re}{\operatorname{Re}}
\newcommand{\im}{\operatorname{Im}}

\theoremstyle{plain}
\newtheorem{thm}{Theorem}[section]

\newtheorem{cor}[thm]{Corollary}
\newtheorem{lem}[thm]{Lemma}

\newtheorem{prop}[thm]{Proposition}

\theoremstyle{remark}
\newtheorem{rem}{Remark}

\newcommand{\abs}[1]{\lvert#1\rvert}
\numberwithin{equation}{section}

\begin{document}

\title[Half-plane confinement and extremal large deviations for the Ginibre ensemble]{What is the probability that all eigenvalues of a Ginibre matrix lie in a half-plane, and how are they distributed?} 

%%%%%%%%%%%%%%%%%%%%%%%%%%%%% author %%%%%%%%%%%%%%%%%%%%%%%%%%%%
\author{Sung-Soo Byun}
\address{Department of Mathematical Sciences and Research Institute of Mathematics, Seoul National University, Seoul 08826, Republic of Korea}
\email{sungsoobyun@snu.ac.kr}

%%%%%%%%%%%%%%%%%%%%%%%%%%%%% author %%%%%%%%%%%%%%%%%%%%%%%%%%%%

\begin{abstract}
We consider the complex Ginibre ensemble, normalised to have the unit disc as its limiting droplet, conditioned to have all its eigenvalues in a prescribed half-plane $\{z\in\mathbb{C}: \operatorname{Re} z \geq a\}$.
The equilibrium measure exhibits two phase transitions identified by Armstrong, Serfaty and Zeitouni: for $a\leq-1$, the wall is inactive and the equilibrium measure is given by the circular law; for $a\in(-1,\sqrt{2})$, part of the mass accumulates on the wall while the rest remains distributed over a two-dimensional domain; for $a\geq\sqrt{2}$, the entire mass is supported on the wall with a semicircle density.
Complementing these results, we obtain an explicit description of the equilibrium measure in the mixed regime $a\in(-1,\sqrt{2})$, including the free boundary of the planar component and the singular density on the wall.
Furthermore, we compute the associated equilibrium energy, thereby obtaining a closed-form expression for the lower tail large deviation rate function of the extremal real part of the spectrum. 
The key ingredient of our approach is a one-sided quadratic regularisation of the hard-wall external potential, which allows us to resolve the mixed-dimensional equilibrium problem through a degenerate limit of explicitly solvable planar equilibrium problems. 
\end{abstract}

\maketitle

%\tableofcontents

\section{Introduction}

Let $G_N$ be the complex Ginibre matrix \cite{BF25}, an $N\times N$ matrix with independent centred complex Gaussian entries of variance $1/N$. Its eigenvalues $z_1,\ldots,z_N$ have joint density
\begin{equation}\label{def of Ginibre density}
\frac{1}{Z_N}\prod_{1\leq j<k\leq N}|z_j-z_k|^2\prod_{j=1}^N e^{-N|z_j|^2}\,dA(z_j),\qquad dA(z)=\frac{dx\,dy}{\pi},
\end{equation}
where $Z_N$ is the partition function. 
It is well known that the empirical eigenvalue distribution converges to the uniform measure on the unit disc, known as the circular law.

In this work, we study the leftward extremum $-\min_{1\leq j\leq N}\re z_j$, which, by reflection symmetry, has the same distribution as $\max_{1\leq j\leq N}\re z_j$. 
Both quantities converge to $1$ in probability as $N\to\infty$, in agreement with the left and right edges of the circular law; see e.g. \cite[Theorem~1]{CESX22}.
Historically, extremal statistics of the real parts of the spectrum play an important role in May's work \cite{May72} on ecosystem stability, where large ecological networks are modelled by random interaction matrices. %This work is often regarded as one of the earliest applications of non-Hermitian random matrices to complex physical systems. 
In this setting, the stability of an equilibrium requires all eigenvalues of the linearised dynamics to lie in the left half-plane, making the rightmost real part of the spectrum the relevant extremal quantity.
Related questions have since attracted considerable attention in the study of complex systems and random landscapes; see e.g. \cite{FK16,BFK21,LFF22,LF25} and references therein.

Beyond the law of large numbers, the typical fluctuations of the extremal real part are described by the Gumbel law \cite{Be10,CESX22,CESX23}. 
More precisely,  for every fixed $u\in\R$, we have
\begin{equation}\label{eq:Gumbel fluctuations}
\lim_{N\to\infty}
\P\biggl[
\min_{1\leq j\leq N}\re z_j
\geq -1-\sqrt{\frac{\gamma_N}{4N}}
-\frac{u}{\sqrt{4N\gamma_N}}
\biggr]
=e^{-e^{-u}},
\end{equation}
where 
$$\gamma_N :=\frac12\bigl( \log N-5\log\log N-\log(2\pi^4) \bigr).$$

This naturally leads to the study of macroscopic deviations from the spectral edge, namely the large deviation regime.
For the upper tail, it was shown in \cite{XZ24} that, for every fixed $a>1$,
\begin{equation}\label{eq:upper tail prob}
\lim_{N\to\infty}\frac{1}{N}
\log\P\Big[
\min_{1\leq j\leq N}\re z_j\leq -a
\Big]
=-(a^2-1-2\log a). 
\end{equation}
%see also \cite{BLO26}. 
The rate function in \eqref{eq:upper tail prob} coincides with that for the upper tail of the spectral radius \cite{CMV16,LGMS18}; cf. \cite[Theorem~2.2]{BLO26} for a general formulation of upper tail large deviations in exterior domains.
Such upper tail large deviation events can be realised by a single eigenvalue escaping the unit disc, without requiring a macroscopic rearrangement of the remaining eigenvalues.
This mechanism accounts for the large deviation speed $N$.
Therefore, the underlying calculation reduces to elementary probability bounds and the exterior asymptotics of the one-point density; see \cite[Section~2.3 and Eqs.~(4.16)--(4.17)]{BLO26}.
%The speed $N$ reflects the fact that such a deviation can be realised by a single eigenvalue escaping beyond the typical spectral boundary, while the remaining eigenvalues retain their macroscopic circular distribution.

The lower tail, on the other hand, is of a fundamentally
different nature. The event
\[
\min_{1\leq j\leq N}\re z_j\geq a,
\qquad a>-1,
\]
requires all eigenvalues to lie in the half-plane
$\{z\in\C:\re z\geq a\}$.
Unlike the upper tail event, this constraint cannot be accommodated by the displacement of a single eigenvalue. Instead, it forces a collective rearrangement of the Coulomb gas, changing its macroscopic equilibrium distribution. Consequently, the natural large deviation speed one may expect is $N^2$, rather than $N$.

This leads to two closely related questions:
\begin{quote}
\begin{center} 
\emph{What is the probability that all eigenvalues
lie in a prescribed half-plane,\smallskip \\ and how are they
distributed under this constraint?} 
\end{center}
\end{quote}
The first concerns the explicit large deviation rate function, while the second asks for the corresponding constrained equilibrium measure.
Since the rate function is determined by the weighted logarithmic energy of the equilibrium measure, a central challenge in addressing these questions is to determine this measure explicitly.

An important contribution to these questions was made by
Armstrong, Serfaty and Zeitouni \cite{ASZ14}. 
By reformulating the associated energy minimisation as an obstacle problem, they established structural and regularity properties of the constrained equilibrium measure. 
In particular, when $a\leq-1$, the circular law remains the constrained equilibrium measure.
For $a>-1$, the analysis in \cite{ASZ14} identifies a transition at $a=\sqrt{2}$.
(Analogous confinement transitions have also been studied for Coulomb gases in other dimensions \cite{FIT26,DKMSS17,BFMS26} and, more generally, for Riesz gases \cite{BLY26}.)
This transition separates the following two regimes; see \cite[Figure 1]{FIT26} and \cite[Figure~3, the case $s=0$]{BLY26} for an illustration.

\begin{itemize}
    \item
    If $a\geq\sqrt{2}$, the constrained equilibrium measure
    is supported entirely on the hard wall $\re z=a$.
    More precisely, \cite[Proposition~3.1]{ASZ14} shows
    that it is given by the semicircle law along the wall:
    \begin{equation} \label{ASZ semicircle}
     \delta_a(dx)\,
    \frac{\sqrt{2-y^2}}{\pi}
    \mathbbm{1}_{\{|y|\leq\sqrt{2}\}}\,dy.
    \end{equation} 
    Thus, at the level of the limiting empirical measure,
    the half-plane constraint leads to a complete collapse
    from a two-dimensional distribution to a one-dimensional
    one. Combining the energy of this measure with the large deviation principle of the empirical measure gives
    \begin{equation}\label{ASZ lower-tail-asymptotics}
    \lim_{N\to\infty}\frac{1}{N^2}
    \log\P\bigl[
    \min_{1\leq j\leq N}\re z_j\geq a
    \bigr]
    =-\Bigl(a^2+\frac12\log 2\Bigr);
    \end{equation}
    cf. \cite[Theorem~2.7 and Eq.~(2.57)]{BFMS26}. %for this asymptotic formula in the broader setting of half-space constrained Coulomb gases.  
   \smallskip 
    \item If $-1<a<\sqrt{2}$, it was shown in \cite[Proposition~3.1]{ASZ14} that a nontrivial planar component persists.
    Their general structural theorem \cite[Theorem~1]{ASZ14} describes the equilibrium measure as the sum of a planar component with
    constant density and a singular component supported on the hard wall.
    Nevertheless, their analysis does not provide an explicit description of the planar support or the density of the singular component. This leaves open the evaluation of the corresponding large deviation rate function and a detailed analysis of the local behaviour of the singular density and the free boundary.
\end{itemize} 

%We mention that analogous confinement transitions have also been studied for Coulomb gases in other dimensions \cite{FIT26,DKMSS17,BFMS26} and, more generally, for Riesz gases \cite{BLY26}.

The intermediate regime $-1<a<\sqrt{2}$ is therefore the central subject of this paper.\footnote{The explicit determination of the constrained equilibrium measure was also raised as a highly non-trivial problem
in \cite{BFK21}. %in the broader context of counting equilibria of large complex systems by instability index; see the discussion following Eq.~(22) therein.
}
In this regime, the planar distribution and the charge accumulated on the wall should be determined simultaneously, giving rise to a nontrivial equilibrium geometry; see Figure~\ref{Fig_droplet}.
We explicitly characterise this geometry, including the planar support and the density of the singular component (Theorem~\ref{thm:hard-wall}), and evaluate the corresponding equilibrium energy (Proposition~\ref{prop:equilibrium-energy}).
This yields an explicit lower tail large deviation rate function (Theorem~\ref{thm:energy-ldp}) and describes the limiting eigenvalue distribution under the half-plane constraint, thereby answering both questions posed in the title.
As a consequence, we also establish further geometric properties of the constrained equilibrium measure (Corollaries~\ref{cor:singular-support}, ~\ref{cor:masses} and ~\ref{cor:tangential-contact}). %, including an explicit formula for the mass accumulated on the hard wall (Corollary~\ref{cor:masses}) and the behaviour of the free boundary near its contact points with the wall, where a nontrivial cusp arises (Corollary~\ref{cor:tangential-contact}).

\section{Main results and discussions}\label{sec:results}

In this section, we state our main results, discuss their consequences, and outline the proof strategy.
In Subsection~\ref{Subsec_results}, we present explicit formulas for the large deviation rate function (Theorem~\ref{thm:energy-ldp}) and the constrained equilibrium measure (Theorem~\ref{thm:hard-wall}).
In Subsection~\ref{Sub_properties of eq msr}, we investigate several geometric properties of the equilibrium measure, including the relation between the support of the singular component and the free boundary (Corollary~\ref{cor:singular-support}), the mass accumulated on the hard wall (Corollary~\ref{cor:masses}), and the behaviour of the free boundary near its contact points with the wall (Corollary~\ref{cor:tangential-contact}).
Finally, in Subsection~\ref{sec:strategy}, we outline the proof strategy based on a one-sided quadratic regularisation of the constrained equilibrium problem.

\subsection{Main results} \label{Subsec_results}
To state our main results, it is convenient to introduce a parametrisation of the hard-wall position $a\in(-1,\sqrt{2})$.
For $q\in(-1,1)$, set
\begin{equation}\label{def of R and a}
\begin{split}
a=a(q) :=\frac{q}{R}+\frac{R}{\pi}(1-q^2)^{3/2}, \qquad R=R(q) :=\biggl(\frac32+\frac{\arcsin q+q\sqrt{1-q^2}}{\pi}\biggr)^{-1/2}. 
\end{split}
\end{equation}
The map $q\mapsto a(q)$ is a strictly increasing bijection
from $(-1,1)$ onto $(-1,\sqrt{2})$.
Equivalently, we often use the angular variable 
\begin{equation} \label{def of alpha angular variable}
\alpha:=\arccos q\in(0,\pi),
\end{equation}
which is particularly convenient for the conformal mapping computations in Section~\ref{sec:conformal}. 
In terms of $\alpha$, the definition \eqref{def of R and a} is equivalent to
\begin{equation}\label{def of alpha and R}
a=R\biggl(\Bigl(2-\frac\alpha\pi\Bigr)\cos\alpha+\frac{1}{\pi}\sin\alpha\biggr), \qquad R=\sqrt{\frac{\pi}{2\pi-\alpha+\sin\alpha\cos\alpha}} . 
\end{equation}

\begin{figure}[t] 
 \centering
	\begin{subfigure}{0.47\textwidth}
		\begin{center}	
			\includegraphics[width=\textwidth]{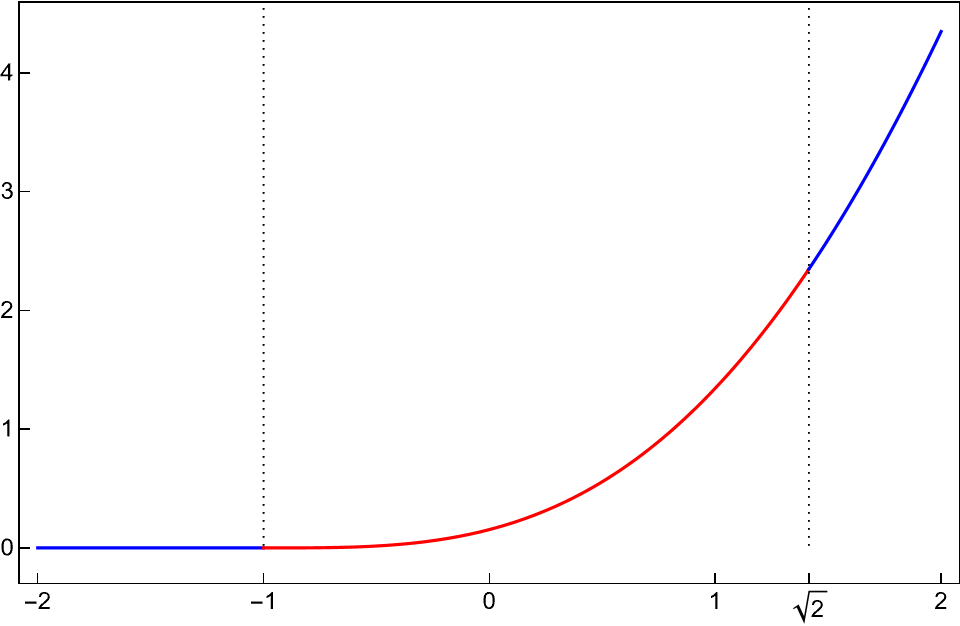}
		\end{center}
		\subcaption{$a \mapsto \Phi(a)$}
	\end{subfigure}	 \quad
	\begin{subfigure}{0.47\textwidth}
		\begin{center}	
			\includegraphics[width=\textwidth]{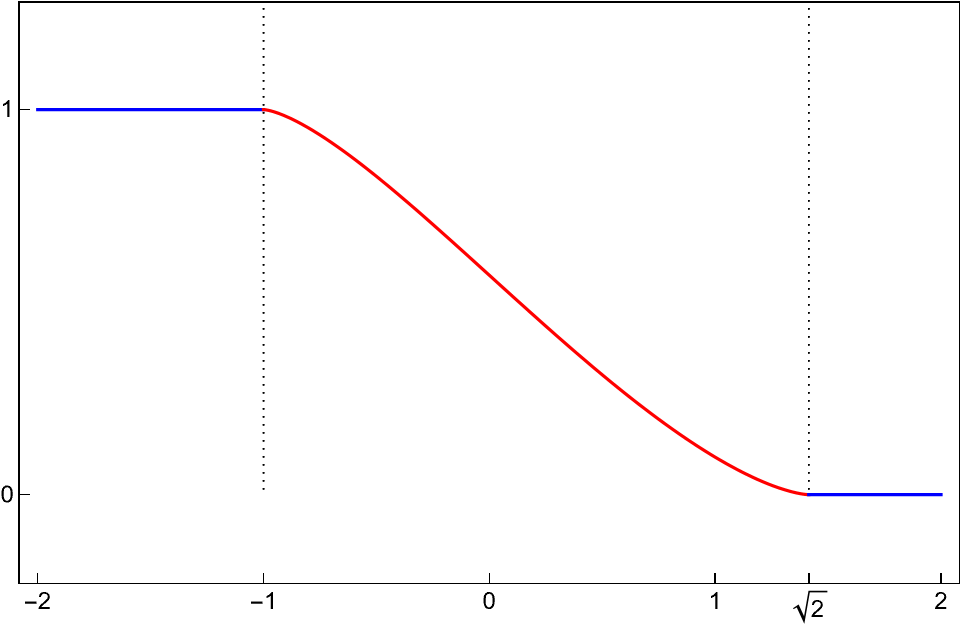}
		\end{center}
		\subcaption{$a \mapsto m_{ \rm bulk }$}
	\end{subfigure}	 
    \caption{
(A) The rate function $a \mapsto \Phi(a)$ defined in
\eqref{def of rate function} and \eqref{def of rate function extended}.
(B) The bulk mass $a \mapsto m_{\rm bulk}$ given explicitly in
\eqref{def of component masses explicit}.
}
    \label{Fig_rate function}
\end{figure}

We define 
\begin{equation} \label{def of rate function} 
\Phi(a) := -\log R+\frac a3\Bigl((6-R^2)a-5Rq\Bigr), \qquad \textup{for } a \in (-1,\sqrt{2}). 
\end{equation}
One can show that $\Phi$ is strictly positive and strictly increasing on $(-1,\sqrt{2})$; see Figure~\ref{Fig_rate function} (A) and Remark~\ref{rem:rate-monotonicity}.   
For instance, for some values of $a$, we have 
\begin{equation*} \Phi(-0.5)\approx 0.0161,\qquad \Phi(0)\approx 0.1548,\qquad \Phi(0.5)\approx 0.5575,\qquad \Phi(1)\approx 1.3443. \end{equation*} 
The function \eqref{def of rate function} plays the role of the large deviation rate function. To be more precise, we have the following.

\begin{thm}[Lower tail large deviation probability]\label{thm:energy-ldp} Let $\{z_j\}_{j=1}^N$ be the eigenvalues of a complex Ginibre matrix with joint distribution given by \eqref{def of Ginibre density}. 
Then for every fixed $a\in (-1,\sqrt{2})$, we have 
\begin{equation}\label{lower-tail-asymptotics}
\lim_{N\to\infty}\frac{1}{N^2}\log\P\bigl[\min_{1\leq j\leq N}\re z_j\geq a\bigr]=-\Phi(a),
\end{equation} 
where $\Phi$ is given by \eqref{def of rate function}. 
\end{thm}

%\medskip 

By \eqref{eq:upper tail prob} and \eqref{ASZ lower-tail-asymptotics}, it is natural to extend the definition \eqref{def of rate function} to all $a \in \R$ by defining 
\begin{equation} \label{def of rate function extended}
\Phi(a):=\begin{cases}
0,&\textup{for } a\leq-1,
\\ 
\displaystyle a^2+\frac12\log2,&\textup{for } a\geq\sqrt{2}. 
\end{cases}
\end{equation} 
Then \eqref{lower-tail-asymptotics} extends from $a\in(-1,\sqrt{2})$ to all $a\in\R$ by the results of \cite{ASZ14}.
See Figure~\ref{Fig_rate function} (A) for the graph of $\Phi$.

\begin{rem}[Regularity of the rate function at the transition points] A straightforward computation shows that the rate function \eqref{def of rate function} has the following asymptotic behaviour near the transition points: 
\begin{equation}   \label{rate-transitions}
\begin{split}
\Phi(a)&=\frac{2^{13/2}}{105\pi}(a+1)^{7/2}+O((a+1)^4),\qquad a\downarrow-1,\\
\Phi(a)&=a^2+\frac12\log2-\frac{2^{15/4}}{105\pi}(\sqrt{2}-a)^{7/2}+O((\sqrt{2}-a)^4),\qquad a\uparrow\sqrt{2}.
\end{split}
\end{equation}
%{\color{red}The formulas \eqref{def of alpha and R} and \eqref{def of rate function} are analytic in $\theta=\pi-\alpha$ at the left endpoint and in $\theta=\alpha$ at the right endpoint.
%Since the inward displacements are $\theta^2/2+O(\theta^3)$ and $\theta^2/\sqrt{2}+O(\theta^3)$, respectively, the differences from the outer branches admit convergent power series in the square roots of these displacements.
%Thus the $k$th derivatives of the two remainders in \eqref{rate-transitions} are $O((a+1)^{4-k})$ and $O((\sqrt{2}-a)^{4-k})$, respectively, for $k=1,2,3$.}
These expansions can be differentiated termwise up to order three.
In particular, $\Phi\in C^3(\mathbb R)$, but $\Phi \not \in C^4(\mathbb R)$ at both transition points.
\end{rem}

The asymptotic formula \eqref{lower-tail-asymptotics} can also be interpreted as a hole probability asymptotic: it describes the large-$N$ decay of the probability that the half-plane $\{z\in\C:\re z<a\}$ contains no eigenvalues.
Related gap and confinement problems have been studied extensively for Hermitian random matrices and one-dimensional log gases; see e.g. \cite{BG97,Fo10,MS14}.
The literature includes explicit rate functions for classical ensembles \cite{DM06,DM08,VMB07,MV09,KPC10,RKP12,MSVV13,MNSV11,BEMN11} and recent refined asymptotics \cite{BSY25,CG21,CFWW25}.
%and results on index distributions and interval counts \cite{MNSV09,MNSV11,MMSV14,MMSV16}.
Furthermore, for one-dimensional Coulomb and Riesz gases, related studies
address extremal statistics and hard-wall confinement
\cite{DKMSS17,DKMSS18,KKKMMS21,KKKMMS22,FMS22}.
%as well as gap probabilities, counting statistics and linear
%statistics \cite{FMS22,KKKMMS24,LDS25}.

In two and higher dimensions, general large deviation and conditioning principles are also available \cite{CGZ14,CFS21}.
Nevertheless, explicit calculations remain largely restricted to settings with rotational symmetry in both the potential and the constraint; see \cite{CFLV17,CFLV18,CFLV19,LGMS18,LMHCKMS19}.
For the Ginibre ensemble and its variants, rotational symmetry can also be combined with the underlying determinantal or Pfaffian structure to obtain explicit formulas for hole probabilities \cite{Fo92,APS09,AS13,AZ15}.
More recently, detailed asymptotic analysis has yielded precise large-gap expansions up to and including the constant term, first for the Ginibre ensemble \cite{Ch23} and subsequently for several of its variants \cite{BP26,AFLS25,No26}.

Beyond rotationally symmetric settings, logarithmic potential theory \cite{ST97}, particularly balayage techniques, has been used to derive the leading-order asymptotics of planar hole probabilities \cite{Ad18,AR17,Ch23a}; see \cite{GN18} for a broader account. 
(We also refer to \cite{CL25,CL26} for recent results on the local behaviour of balayage measures.)
The applicability of these formulas depends on the geometry of the hole relative to the unconstrained droplet. 
For instance, the framework of \cite{Ch23a} assumes that the boundary of the hole is contained in the original equilibrium support, a condition that accommodates a broad class of non-radial and even unbounded holes.

In contrast to the settings considered above, the half-plane hole studied here breaks rotational symmetry, and its boundary is not contained in the original droplet.
The explicit evaluation of the rate function therefore requires a different approach.
To our knowledge, Theorem~\ref{thm:energy-ldp} provides the first fully explicit solution to a hole probability problem of this type.
%Theorem~\ref{thm:energy-ldp} provides an explicit rate function for this non-radial hole probability throughout the mixed regime $-1<a<\sqrt{2}$, including the range in which the hard wall cuts through the original droplet.

\medskip 

We next turn to the eigenvalue distribution conditioned on $\re z_j>a$ for all $j=1,\ldots,N$.
To formulate our result, we first introduce the associated logarithmic energy minimisation problem.
For a given external potential $Q:\C\to\R\cup\{+\infty\}$, define
\begin{equation}\label{def of I_Q}
I_Q[\mu]
:=\int_{\C^2}\log\frac{1}{|z-w|}\,d\mu(z)\,d\mu(w)
+\int_\C Q(z)\,d\mu(z).
\end{equation}
Under the standard admissibility assumptions on $Q$,
this functional has a unique minimiser $\mu_Q$ among probability measures on $\C$, called the \textit{equilibrium measure}.
Its support $S_Q:=\operatorname{supp}\mu_Q$ is called
the \textit{droplet}. 
For a given external potential $Q$, determining the associated equilibrium measure is therefore a natural problem, commonly referred to as the planar equilibrium measure problem. 

The planar equilibrium measure problem plays an important role in random matrix theory, often providing the starting point for further asymptotic analysis, including microscopic scaling limits or free energy expansions.
Nevertheless, explicit solutions are in general difficult to obtain in two dimensions, where determining the equilibrium measure typically requires identifying an unknown free boundary.
Following early developments linking planar equilibrium problems to conformal mapping methods \cite{WZ00,EF05}, explicit descriptions of droplets have been obtained for several classes of potentials without an active hard wall; see e.g. \cite{ABK21,BBLM15,BM15,BK12,BS20,By24,BY26,BFL25,CK22,KKL24,LD21,BH09}.
%These developments have been motivated, among other things, by the search for non-Hermitian analogues of classical random matrix distributions and by the analysis of critical phenomena through Riemann--Hilbert methods.

%In a complementary direction, balayage techniques have proved effective in the study of hole probabilities \cite{Ad18,AR17,Ch23a}.
%As discussed above, these results concern configurations in which the boundary of the hole lies within the unconstrained droplet.
%In this setting, the constrained equilibrium measure can be obtained by sweeping the excluded mass onto the prescribed boundary while leaving the remaining bulk measure unchanged.

The half-plane constraint condition we consider is encoded by the potential
\begin{equation}\label{def of Q_a}
Q_a(z):=
\begin{cases}
|z|^2, & \textup{if }\re z\geq a,\\[2pt]
+\infty, & \textup{otherwise},
\end{cases}
\qquad a\in\R.
\end{equation}
With the convention $Q_{-\infty}(z):=|z|^2$, the case
$a=-\infty$ corresponds to the unconstrained Ginibre ensemble.
For finite $a$, replacing the Gaussian weight $e^{-N|z|^2}$
in \eqref{def of Ginibre density} by $e^{-NQ_a(z)}$ and adjusting the normalising constant gives the joint eigenvalue distribution conditioned on $\min_{1\leq j\leq N}\re z_j>a$.

Our aim is to determine explicitly the equilibrium measure associated with \eqref{def of Q_a}.
In the mixed regime $a \in (-1,\sqrt{2})$, this problem couples an unknown free boundary to a singular measure supported on the hard wall; see Figure~\ref{Fig_droplet}. 
%The shape of the two-dimensional component and the support and density of the singular component must therefore be determined simultaneously.
%Since the constraint also deforms the remaining bulk, the balayage construction described above does not directly yield the desired measure.
This interaction between the free boundary and the singular component is the main difficulty in obtaining an explicit solution.

%\medskip 

\begin{figure}[t]
  \centering
	\begin{subfigure}{0.48\textwidth}
		\begin{center}	
			\includegraphics[width=\textwidth]{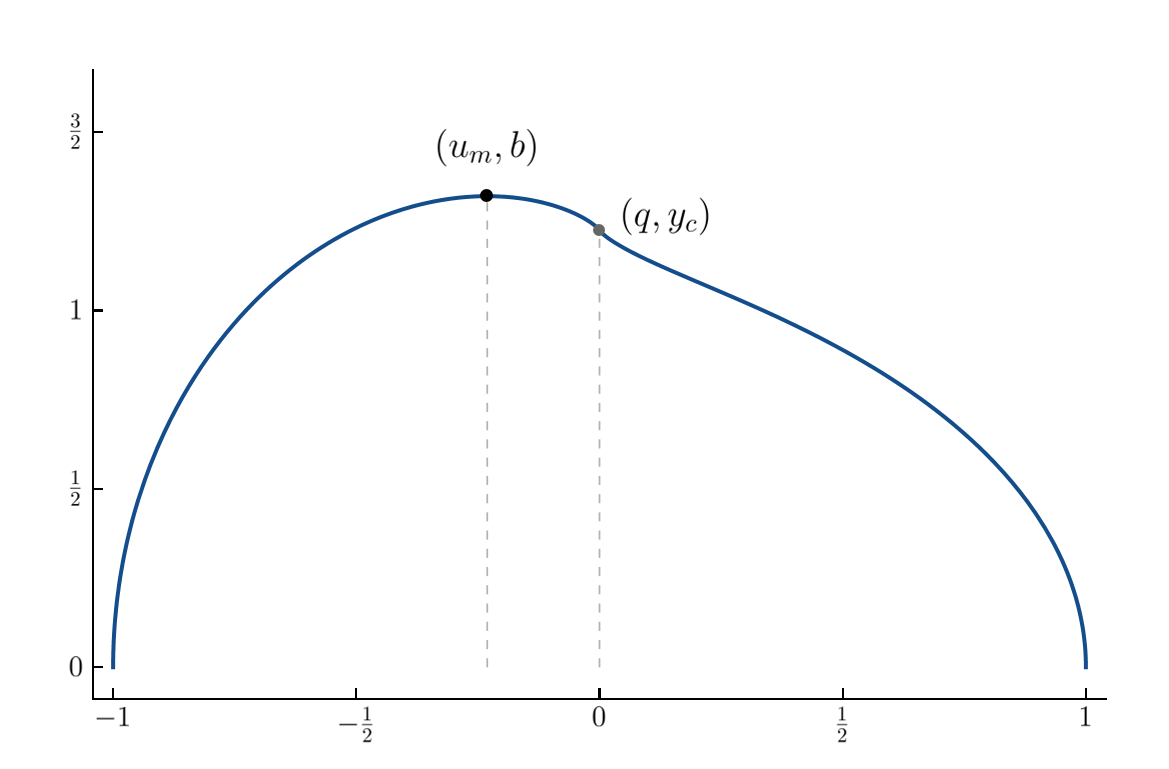}
		\end{center}
		\subcaption{$q=0, a \approx 0.26$}
	\end{subfigure}	 
	\begin{subfigure}{0.48\textwidth}
		\begin{center}	
			\includegraphics[width=\textwidth]{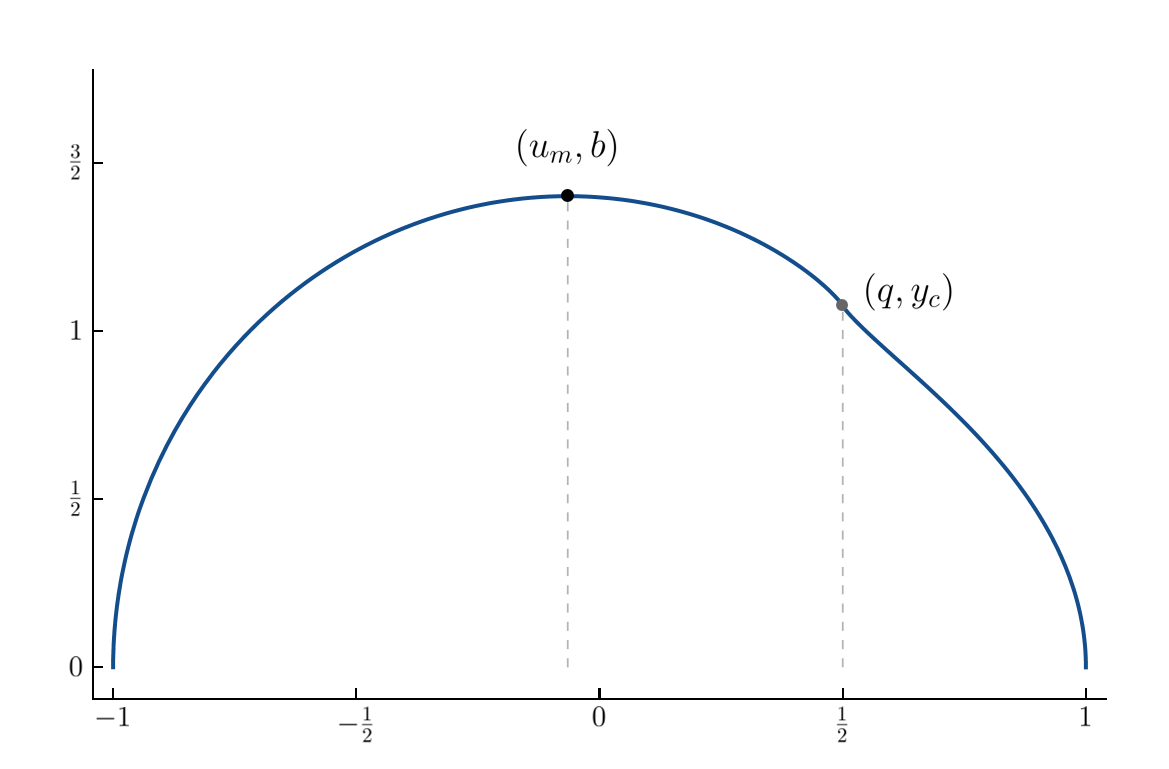}
		\end{center}
		\subcaption{$q=0.5, a \approx 0.83$}
	\end{subfigure}	 
\caption{Graphs of the function $u \mapsto Y(u)$ given in \eqref{def of Y}. } \label{Fig_graphY}
\end{figure}

\begin{figure}[t]
	\begin{comment} \begin{subfigure}{0.32\textwidth}
		\begin{center}	
			\includegraphics[width=0.9\textwidth]{Droplet_a05n_N128.png}
		\end{center}
		\subcaption{$a=-0.5, N=128$}
	\end{subfigure}	 
	\begin{subfigure}{0.32\textwidth}
		\begin{center}	
			\includegraphics[width=0.9\textwidth]{Droplet_a0_N128.png}
		\end{center}
		\subcaption{$a=0, N=128$}
	\end{subfigure}	 
    	\begin{subfigure}{0.32\textwidth}
		\begin{center}	
			\includegraphics[width=0.9\textwidth]{Droplet_a05_N128.png}
		\end{center}
		\subcaption{$a=0.5, N=128$}
	\end{subfigure}	 

    	\begin{subfigure}{0.32\textwidth}
		\begin{center}	
			\includegraphics[width=0.9\textwidth]{Droplet_a05n_N256.png}
		\end{center}
		\subcaption{$a=-0.5, N=256$}
	\end{subfigure}	 
	\begin{subfigure}{0.32\textwidth}
		\begin{center}	
			\includegraphics[width=0.9\textwidth]{Droplet_a0_N256.png}
		\end{center}
		\subcaption{$a=0, N=256$}
	\end{subfigure}	 
    	\begin{subfigure}{0.32\textwidth}
		\begin{center}	
			\includegraphics[width=0.9\textwidth]{Droplet_a05_N256.png}
		\end{center}
		\subcaption{$a=0.5, N=256$}
	\end{subfigure}	 
	\end{comment}
     	\begin{subfigure}{0.32\textwidth}
		\begin{center}	
			\includegraphics[width=0.9\textwidth]{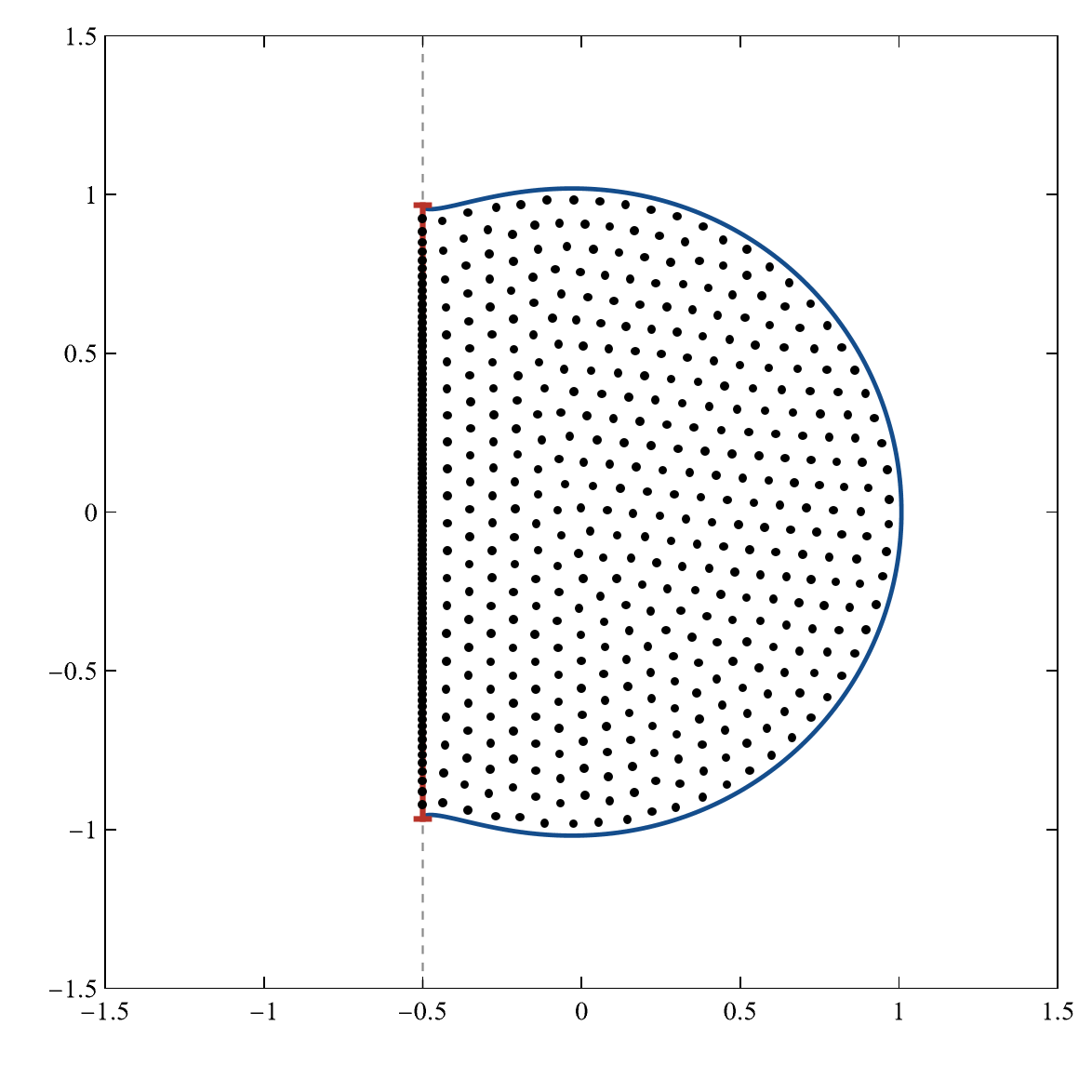}
		\end{center}
		\subcaption{$a=-0.5$}
	\end{subfigure}	 
	\begin{subfigure}{0.32\textwidth}
		\begin{center}	
			\includegraphics[width=0.9\textwidth]{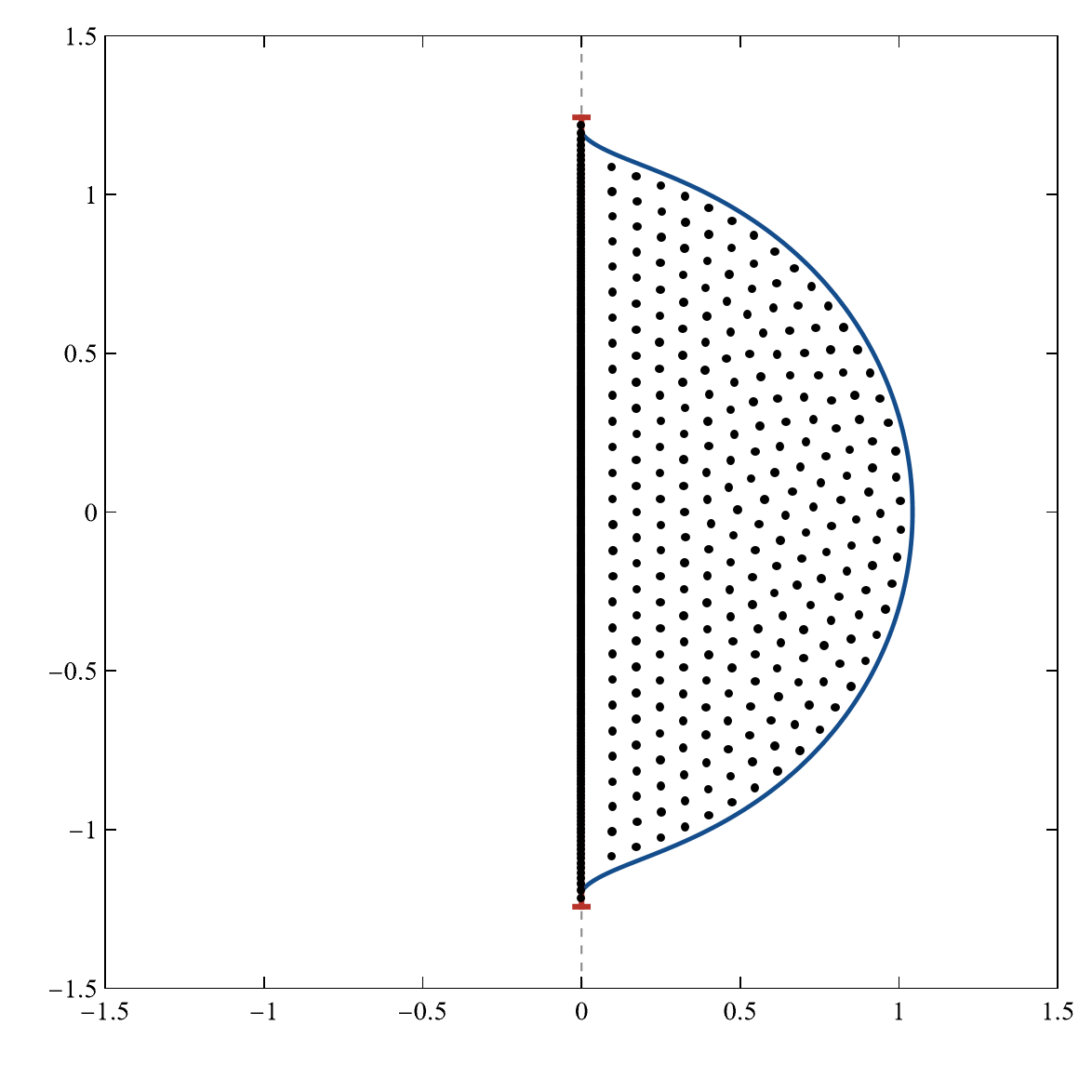}
		\end{center}
		\subcaption{$a=0$}
	\end{subfigure}	 
    	\begin{subfigure}{0.32\textwidth}
		\begin{center}	
			\includegraphics[width=0.9\textwidth]{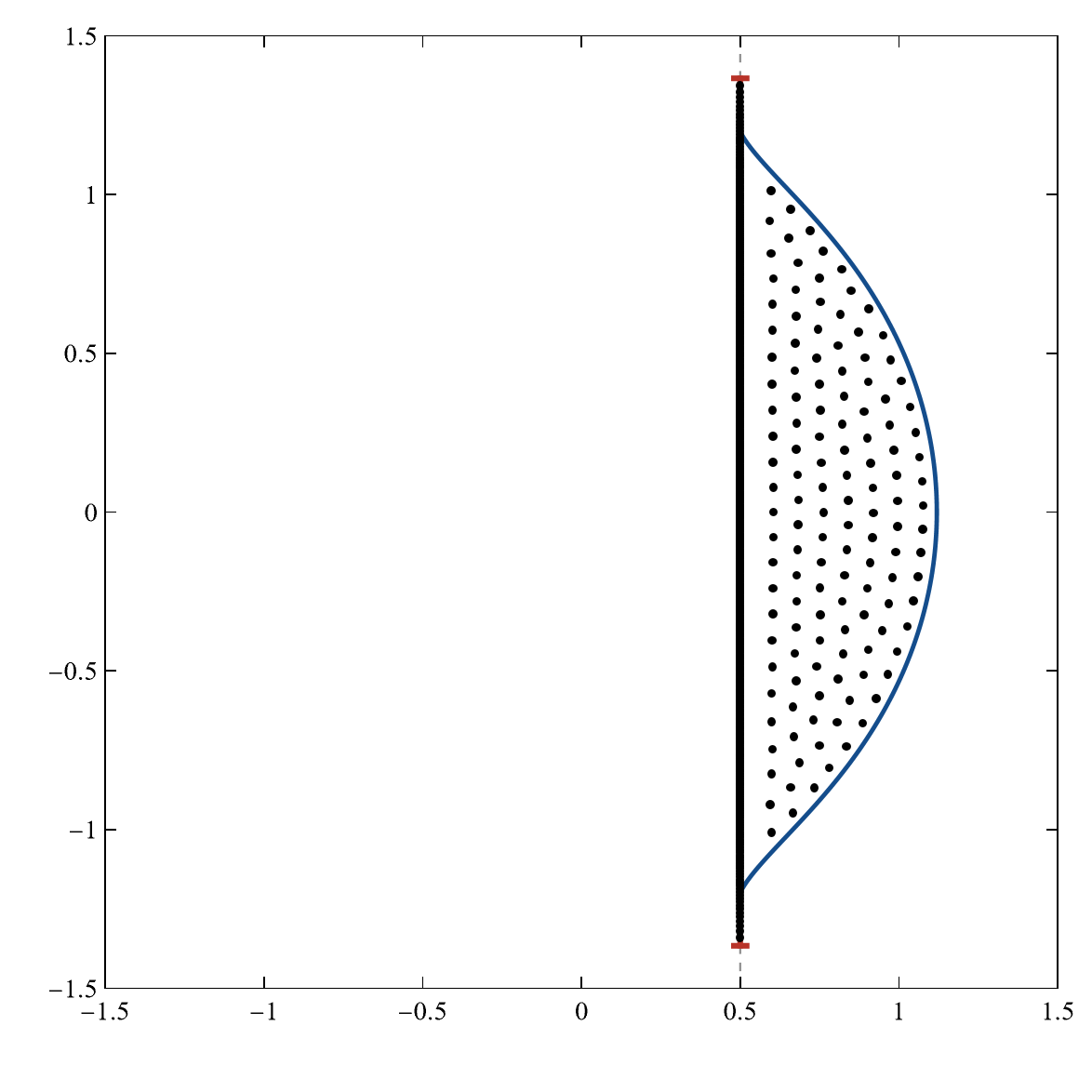}
		\end{center}
		\subcaption{$a=0.5$}
	\end{subfigure}	 

    	\begin{subfigure}{0.32\textwidth}
		\begin{center}	
			\includegraphics[width=0.9\textwidth]{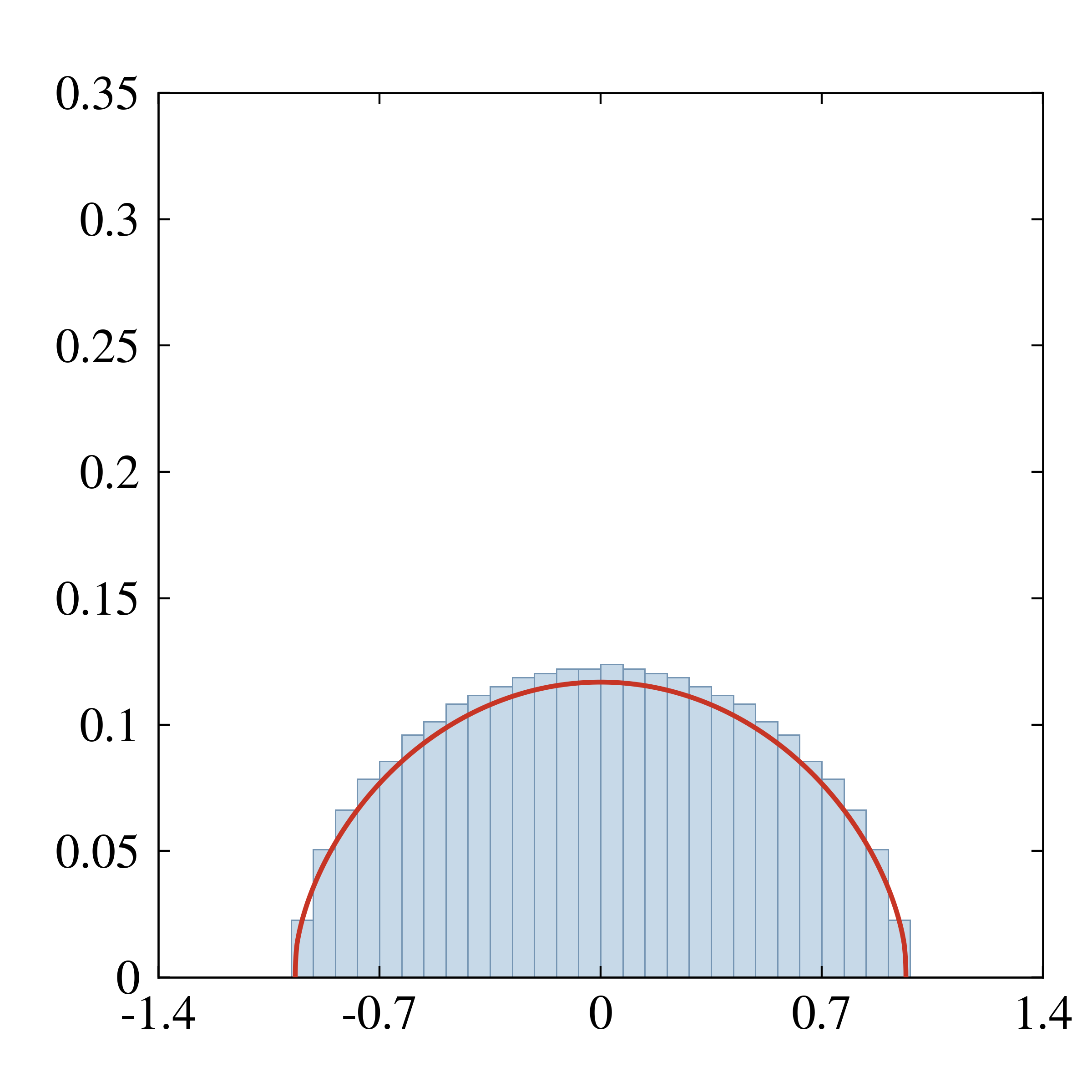}
		\end{center}
		\subcaption{$a=-0.5$}
	\end{subfigure}	 
	\begin{subfigure}{0.32\textwidth}
		\begin{center}	
			\includegraphics[width=0.9\textwidth]{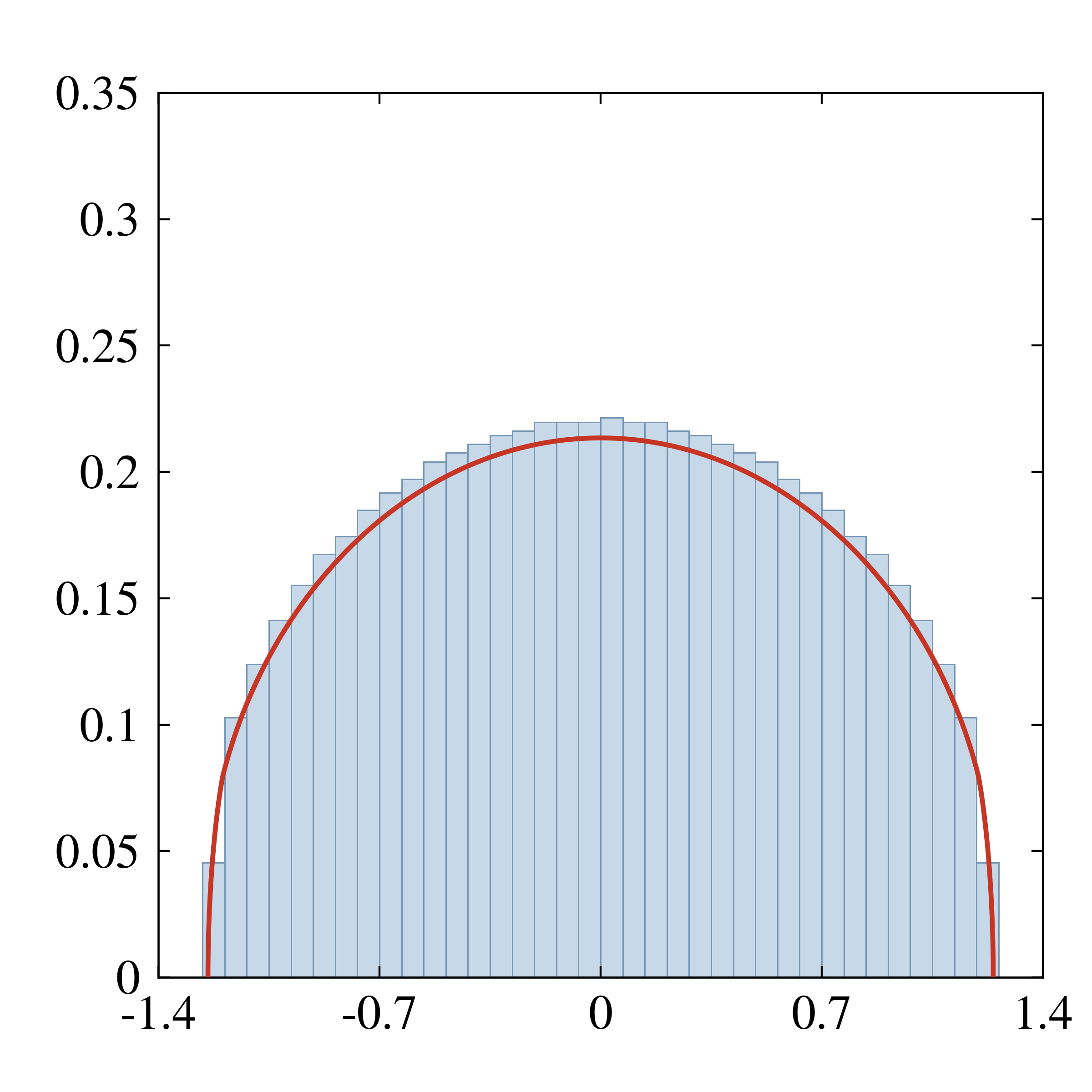}
		\end{center}
		\subcaption{$a=0$}
	\end{subfigure}	 
    	\begin{subfigure}{0.32\textwidth}
		\begin{center}	
			\includegraphics[width=0.9\textwidth]{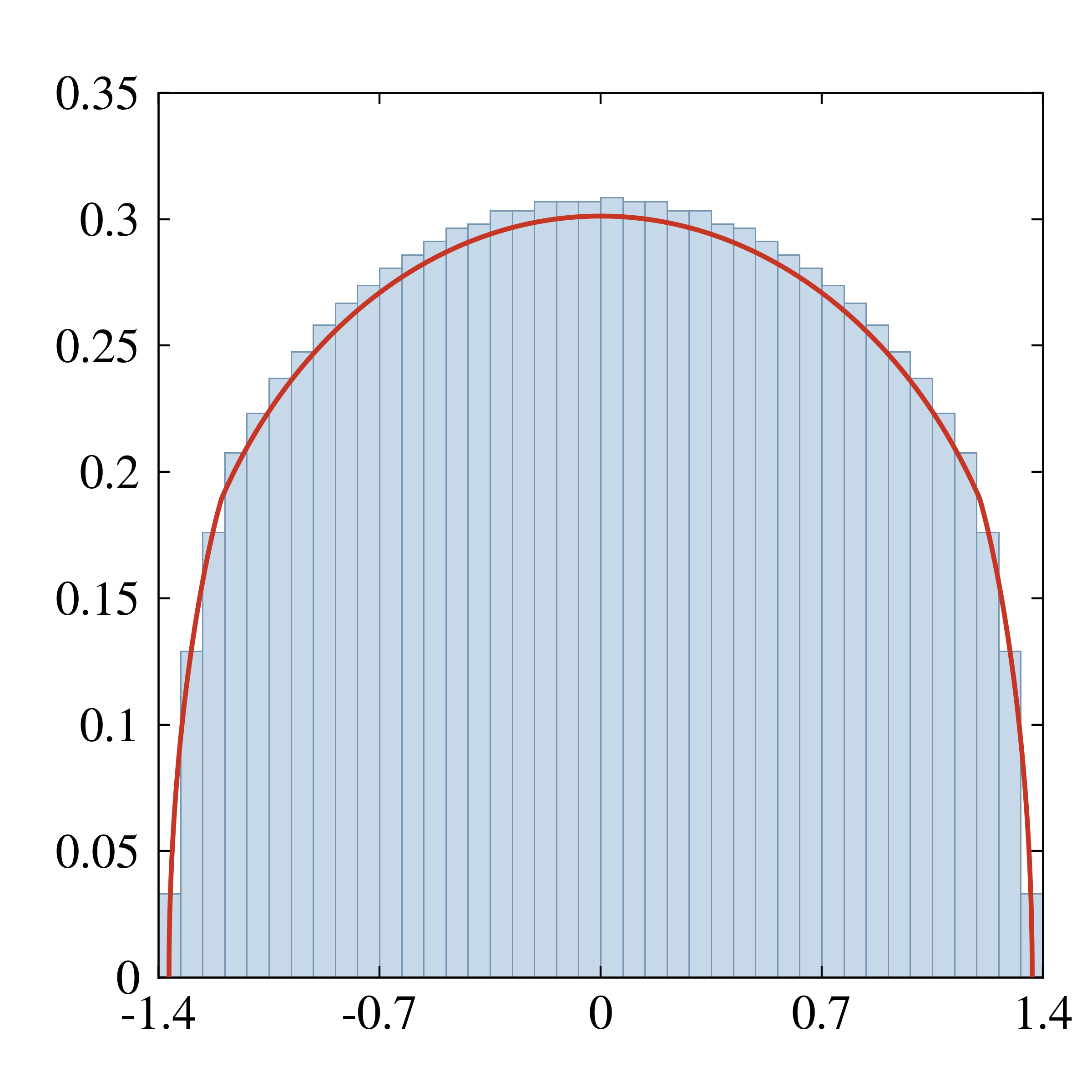}
		\end{center}
		\subcaption{$a=0.5$}
	\end{subfigure}	 
	\caption{Numerical illustration of Theorem~\ref{thm:hard-wall} for $a=-0.5,0,0.5$ from left to right. 
(A)--(C): Approximate Fekete configurations with $N=512$ (black points), together with the theoretical free boundaries (blue curves) and the hard walls $\re z=a$ (grey dashed lines). The red marks indicate the endpoints $a\pm ib$ of the singular support.
(D)--(F): Histograms of the wall points from approximate Fekete configurations with $N=8192$, plotted in the coordinate $y=\im z$ and compared with the theoretical singular density $\rho_a(y)$ (red curves).  
}
\label{Fig_droplet}
\end{figure}

To present the equilibrium measure explicitly, we first introduce some notation and auxiliary functions.
For a given $q \in (-1,1)$, we define 
\begin{equation}\label{def of Y}
Y(u):=\frac R\pi\biggl[(2\pi-\arccos q)\sqrt{1-u^2}-(u-q)\log\frac{1-qu+\sqrt{(1-q^2)(1-u^2)}}{|u-q|}\biggr], \qquad u \in [-1,1]. 
\end{equation}
Here, the value at $u=q$ is defined by continuity. Set 
\begin{equation} 
y_c:=Y(q)=\frac R\pi(2\pi-\arccos q)\sqrt{1-q^2}.
\end{equation} 
On $(-1,q)$, the function $Y$ has a unique maximum at the solution $u_m$.
Set 
\begin{equation}
b:=Y(u_m)>y_c. 
\end{equation}
The function $Y$ is strictly increasing on $[-1,u_m]$ and strictly decreasing on $[u_m,q]$.
We define the corresponding inverse branches by
\begin{equation}\label{def of u pm}
\begin{split}
u_-(y)
&:=\bigl(Y|_{[-1,u_m]}\bigr)^{-1}(y),
\quad \textup{for } 0\leq y\leq b,
\\
u_+(y)
&:=\bigl(Y|_{[u_m,q]}\bigr)^{-1}(y),
\,\,\, \quad \textup{for } y_c\leq y\leq b.
\end{split}
\end{equation}
See Figure~\ref{Fig_graphY} for the graph of $Y$. The properties of $Y$ stated above, which ensure that the inverse branches in \eqref{def of u pm} are well defined, are proved in Lemma~\ref{lem:height-properties}.

%\medskip 

We now present our result on the constrained equilibrium measure associated with \eqref{def of Q_a}. 

\begin{thm}[Constrained equilibrium measure]\label{thm:hard-wall} 
Let $a\in(-1,\sqrt{2})$ be parametrised by $q\in(-1,1)$ as in \eqref{def of R and a}, and let $Q_a$ be defined by \eqref{def of Q_a}.
Then the equilibrium measure $\mu_{Q_a}$ associated with $Q_a$ is given by  
\begin{equation}\label{hard-measure}
d\mu_{Q_a}(x+iy):=\mathbbm{1}_{D_a}(x+iy)\,dA(x+iy)+\delta_a(dx)\rho_a(y)  \mathbbm{1}_{\{|y|\leq b\}} \,dy,
\end{equation}
where
\begin{equation}\label{def of D_a}
D_a:=\biggl\{x+iy:a<x<a+R(1-q),\quad |y|<Y(q+\tfrac{x-a}{R})\biggr\}
\end{equation}
and 
\begin{equation}\label{def of rho_a}
    \rho_a(y):=\frac{R}{\pi}
    \begin{cases}
        q-u_-(|y|), &\textup{for } 0\leq |y|\leq y_c,\\[2pt]
        u_+(|y|)-u_-(|y|), &\textup{for } y_c<|y|<b.
    \end{cases}
\end{equation}
Here, $R$, $Y$ and $u_\pm$ are defined in \eqref{def of R and a}, \eqref{def of Y} and \eqref{def of u pm}, respectively.
\end{thm}

Building on the structural analysis \cite{ASZ14}, Theorem~\ref{thm:hard-wall} provides an explicit characterisation of the equilibrium measure throughout the mixed regime, resolving the previously undetermined free boundary and singular density on the wall.

Note that the function $Y$ completely determines the equilibrium measure. In particular, its restriction to $(-1,q)$ encodes the density of the singular component, while its restriction to $(q,1)$ describes the shape of the two-dimensional droplet.  

By Theorem~\ref{thm:hard-wall}, the support of $\mu_{Q_a}$ is given by
\begin{equation} 
S_{Q_a}=\overline{D_a}\cup\{a+iy:|y|\leq b\}.
\end{equation} 
In particular, the upper free boundary of $D_a$ is parametrised by
\begin{equation}\label{bulk-boundary}
z=a+R(u-q)+iY(u),\qquad q\leq u\leq1,
\end{equation}
and the lower free boundary is its reflection in the real axis.

In general, explicit descriptions of planar droplets often involve several auxiliary parameters determined through a coupled system of algebraic equations; see e.g. \cite{BY26,KKL24}. 
In the present problem, despite the coexistence of a two-dimensional bulk and a singular wall component, the family of droplets admits an explicit parametrisation in terms of a single parameter $q$.%, with the corresponding wall position $a$ also given explicitly.
%This is particularly noteworthy since the free boundary and the support and density of the singular component must be determined simultaneously.

Figure~\ref{Fig_droplet} compares the explicit equilibrium measure in Theorem~\ref{thm:hard-wall} with approximate Fekete configurations obtained by numerical energy minimisation; see Remark~\ref{rem:Fekete}.
The configurations show good agreement with the droplet in Theorem~\ref{thm:hard-wall}, while the accumulation of points along the hard wall reflects the singular component.
%The corresponding histograms also agree well with the theoretical density $\rho_a$.

\begin{rem}[Fekete-point approximation]
\label{rem:Fekete}
Weighted Fekete configurations provide a discrete counterpart of the equilibrium measure.
In the present setting, they minimise
\[
\frac{1}{N}\sum_{j=1}^N |z_j|^2
+\frac{2}{N^2}\sum_{1\leq j<k\leq N}\log\frac{1}{|z_j-z_k|}
\]
subject to $\re z_j\geq a$ for every $j$.
This is the discrete analogue of \eqref{def of I_Q}, with the diagonal self-interactions omitted.
For Figure~\ref{Fig_droplet}, we compute approximate minimisers under these constraints and use their empirical measures $\frac{1}{N}\sum_{j=1}^N\delta_{z_j}$ to approximate $\mu_{Q_a}$.

To examine the singular component, we select points satisfying $|\re z_j-a|<\varepsilon$, where $\varepsilon$ is a small numerical tolerance, and form histograms of their imaginary parts.
Each selected point retains its mass $1/N$, so the histogram integrates to the fraction of points selected, rather than to one.
This normalisation allows a direct comparison with the singular density $\rho_a$.
\end{rem}

\subsection{Properties of the equilibrium measure} \label{Sub_properties of eq msr}

In this subsection, we present several properties of the equilibrium measure that follow from the explicit formulas in Theorem~\ref{thm:hard-wall}. %Most of these are immediate consequences of the formulas given above. 

The first concerns the extent of the singular support relative to the two-dimensional droplet.

\begin{cor}[Extension of the singular support]
\label{cor:singular-support}
For every $a\in(-1,\sqrt{2})$, the support $\{a+iy: |y| \le b\}$ of the singular component in \eqref{hard-measure} extends strictly beyond the contact points $a\pm iy_c$ of the two-dimensional droplet with the hard wall, i.e. $b>y_c.$ 
\end{cor}

We now turn to the distribution of mass between the bulk and the wall.
Denote the masses of the absolutely continuous and singular components by 
\begin{equation}\label{def of component masses}
m_{\rm bulk}:=\int_{D_a}dA,\qquad m_{\rm wall}:=\int_\R\rho_a(y)\,dy.
\end{equation}
Then we have the following. 

\begin{cor}[Component masses]\label{cor:masses}
The masses in \eqref{def of component masses} are given by
\begin{equation}\label{def of component masses explicit}
m_{\rm bulk}=\frac{\arccos q-aR\sqrt{1-q^2}}{\pi},\qquad m_{\rm wall}=1-m_{\rm bulk}.
\end{equation}
Here, $q$ and $R$ are given by \eqref{def of R and a}.
\end{cor}

Figure~\ref{Fig_rate function} (B) shows how the bulk mass varies with the wall position $a$.

We next examine the local geometry at the contact points $a\pm iy_c$.
Although the singular support extends beyond these points, the free boundary of the two-dimensional droplet meets the hard wall tangentially. 

\begin{cor}[Tangential contact with the hard wall]
\label{cor:tangential-contact}
For every $a\in(-1,\sqrt{2})$, the free boundary of $D_a$ meets the hard wall tangentially at $a\pm iy_c$, with zero interior contact angle. 
\end{cor}

The tangential contact in Corollary~\ref{cor:tangential-contact} gives rise to logarithmic cusps of $D_a$ at $a\pm iy_c$.
By symmetry, it suffices to consider the upper contact point, where we introduce the local coordinates $h=x-a$ and $s=y_c-y$.
Along the free boundary,
\[
s=y_c-Y\Bigl(q+\frac hR\Bigr)
=\frac h\pi\log\frac1h+O(h),
\qquad h\downarrow0,
\]
or equivalently $h\sim\pi s/\log(1/s)$ as $s\downarrow0$.
Thus, the cusp width is $o(s)$ but decays more slowly than $s^{1+\varepsilon}$ for every $\varepsilon>0$, distinguishing these cusps from analytic cusps of finite type $(\nu,2)$ (cf. \cite{LM16,MR25,AKMW20}).

\begin{figure}
    \centering
    \includegraphics[width=0.75\linewidth]{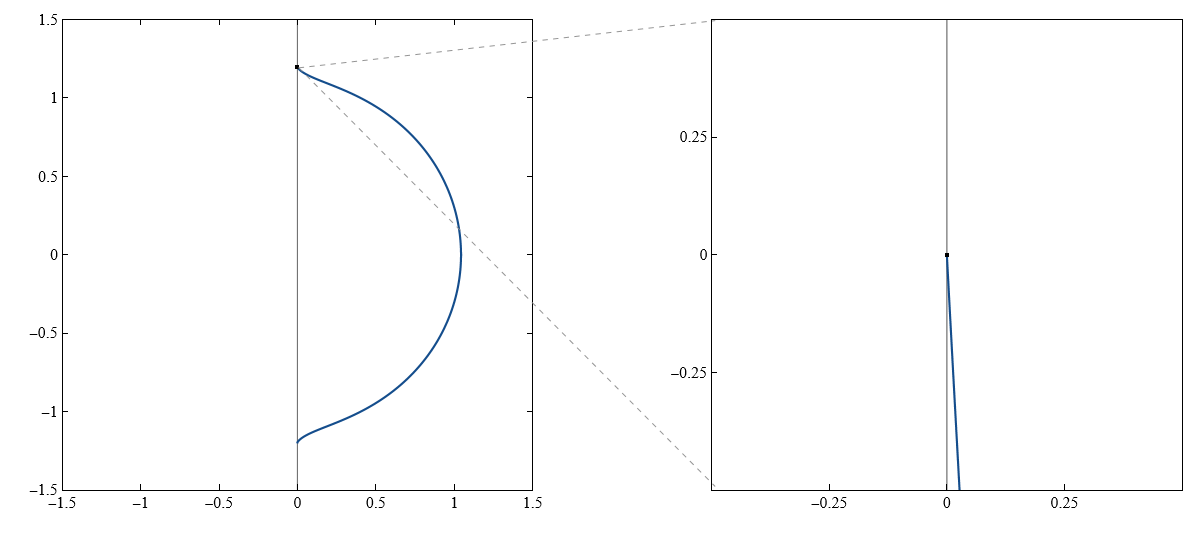}
     \caption{The free boundary of the two-dimensional droplet $D_a$ (blue) and the hard wall (grey), where $a=0$. The right panel shows a magnified neighbourhood of the upper contact point $iy_c$ in the coordinates $(x/\ell,(y-y_c)/\ell)$ with $\ell=10^{-24}$. %Both coordinate directions are magnified by the same factor. %The enlargement illustrates the tangential contact, whose logarithmically slow convergence makes it difficult to discern in the full droplet.
     }
    \label{Fig_zooming}
\end{figure}

The explicit parametrisation also shows that the angle between the free-boundary tangent and the hard wall is asymptotic to
$\pi/\log(1/h)$.
This logarithmically slow decay explains why the contact may appear non-tangential at ordinary plotting scales, with very high magnification needed to discern the tangency; see Figure~\ref{Fig_zooming}.

\begin{rem}[Symmetry and boundary behaviour]\label{rem:boundary}
By construction, the equilibrium measure is symmetric about the real axis. In particular, the singular density $\rho_a$ is even, continuous on $\R$ and strictly positive on $(-b,b)$, with
\[
\rho_a(0)=\frac R\pi(1+q).
\]
At the upper wall endpoint, we have 
\begin{equation}\label{tip-asymptotic}
\rho_a(y)\sim\frac{2R}{\pi}\sqrt{\frac{2(b-y)}{-Y''(u_m)}},\qquad y\uparrow b,
\end{equation}
where $Y''(u_m)<0$. 
\begin{comment} The bulk contact has a different behaviour: if $h=x-a\downarrow0$ along the upper free boundary, then
\begin{equation}\label{contact-asymptotic}
y_c-y=\frac h\pi\log\frac1h+O(h).
\end{equation}
Thus the free boundary meets the wall with a vertical tangent. At $y_c$, the density and its first derivative match across the contact, whereas its second derivative on the overhang side is unbounded. More precisely,
\begin{equation}\label{density-contact-asymptotic}
\rho_a(y)-\frac R\pi(q-u_-(y))\sim-\frac{y-y_c}{\log(1/(y-y_c))},\qquad y\downarrow y_c.
\end{equation}
The term subtracted here is the smooth continuation of the central density formula. The corresponding statements at the lower contact and endpoint follow by symmetry.  
\end{comment}
\end{rem}

\begin{rem}[The two confinement transitions]\label{rem:transitions}
As $q\downarrow-1$, the measure tends to the circular law and the wall mass vanishes. More precisely, we have
\begin{equation}\label{left-transition}
%a+1\sim1+q,\qquad 
m_{\rm wall}\sim\frac{4\sqrt{2}}{3\pi}(1+q)^{3/2},\qquad b-y_c\sim\frac{4e^{-2}}\pi(1+q)\exp\biggl(-\frac\pi{\sqrt{2(1+q)}}\biggr).
\end{equation}
The second relation follows by expanding the equation $Y'(u_m)=0$ and the height difference $Y(u_m)-Y(q)$ as $q\downarrow-1$.
This shows that the overhang is exponentially smaller than the bulk contact height near $a=-1$. 
\begin{comment} 
{\color{red}For the second relation, write $\ve=\pi-\alpha$ and $u_m=\cos(\alpha+\eta)$, where $\eta>0$.
By \eqref{height-derivative}, uniformly for $0<s\leq\ve/2$,
\[
\frac{\pi}{R\sin(\alpha+s)}\frac d{ds}Y(\cos(\alpha+s))
=\log\frac{2\sin\alpha}{s}+(2\pi-\alpha)\cot\alpha-1+O(s/\ve^2).
\]
For fixed $\delta\in(0,\pi)$, the right-hand side has opposite signs at $s=\ve e^{-(\pi+\delta)/\ve}$ and $s=\ve e^{-(\pi-\delta)/\ve}$, so uniqueness of the maximum gives $\eta=o(\ve^k)$ for every fixed $k>0$.
Setting $s=\eta$, we obtain
\[
\log\frac{2\sin\alpha}{\eta}=1-(2\pi-\alpha)\cot\alpha+o(1)=\frac\pi\ve+2+o(1),\qquad \eta\sim2\ve e^{-2-\pi/\ve}.
\]
Using the vanishing derivative at $s=\eta$ to cancel the constant terms and integrating over $0<s<\eta$ gives
\[
b-y_c\sim\frac{R\sin\alpha}{\pi}\int_0^\eta\log\frac\eta s\,ds\sim\frac{2e^{-2}}\pi\ve^2e^{-\pi/\ve}.
\]
Since $\ve=\sqrt{2(1+q)}+O((1+q)^{3/2})$, this proves the second relation in \eqref{left-transition}.}
\end{comment}

As $q\uparrow1$, the planar component disappears and the wall density tends to $\pi^{-1}\sqrt{2-y^2}\,\mathbbm{1}_{\{|y|\leq\sqrt{2}\}}$. More precisely,
\begin{equation}\label{right-transition}
\sqrt{2}-a\sim\sqrt{2}(1-q),\qquad m_{\rm bulk}\sim\frac{4\sqrt{2}}{3\pi}(1-q)^{3/2}\sim\frac{2^{7/4}}{3\pi}(\sqrt{2}-a)^{3/2}.
\end{equation}
Indeed, $R\to1/\sqrt{2}$ and $Y(u)\to\sqrt{2}\sqrt{1-u^2}$, so $u_\pm(y)\to\pm\sqrt{1-y^2/2}$ for $0<y<\sqrt{2}$. Substitution in \eqref{def of rho_a} recovers the semicircle law at the transition.
\end{rem}

\begin{rem}[Scaling limits]
Although beyond the scope of this paper, a natural direction for further investigation is the microscopic behaviour of the constrained particles.
In view of the bulk and edge universality results for determinantal Coulomb gases \cite{AHM11,HW21,CW25}, one expects the Ginibre kernel in the interior of $D_a$, the Faddeeva kernel along its regular free boundary, and the universal hard-edge kernel along the wall for $|y|<y_c$.

The situation is less clear along the portion of the wall where $y_c<|y|<b$, which is separated from the planar component. The absence of a neighbouring planar component raises the question of whether the local statistics exhibit features of one-dimensional universality, such as the sine-kernel statistics.
Similarly, the square-root decay \eqref{tip-asymptotic} at $|y|=b$ suggests the characteristic $N^{-2/3}$ scaling of the Airy universality class; see \cite{DKMVZ99} for the corresponding universality results in one dimension.

Of particular interest are the contact points $a\pm iy_c$, where the free boundary meets the hard wall tangentially, giving rise to a logarithmic cusp. 
The microscopic behaviour near these points is expected to reflect the local geometry of the support and may give rise to new types of scaling limits; see \cite{AKMW20,KLY25} for related investigations of singular boundary points in planar Coulomb gases.
\end{rem}

\subsection{Strategy of the proof}\label{sec:strategy}

We conclude this section by outlining the overall strategy of the proof.

By the standard large deviation principle for the empirical measure, the rate function in Theorem~\ref{thm:energy-ldp} is determined by the weighted energy of the constrained equilibrium measure.
Once this measure is explicitly identified in Theorem~\ref{thm:hard-wall}, its energy can be evaluated using logarithmic potential theory; see Proposition~\ref{prop:equilibrium-energy}.
Thus, the main task is to obtain an explicit description of the constrained equilibrium measure.

\begin{figure}[t]
     	\begin{subfigure}{0.32\textwidth}
		\begin{center}	
			\includegraphics[width=\textwidth]{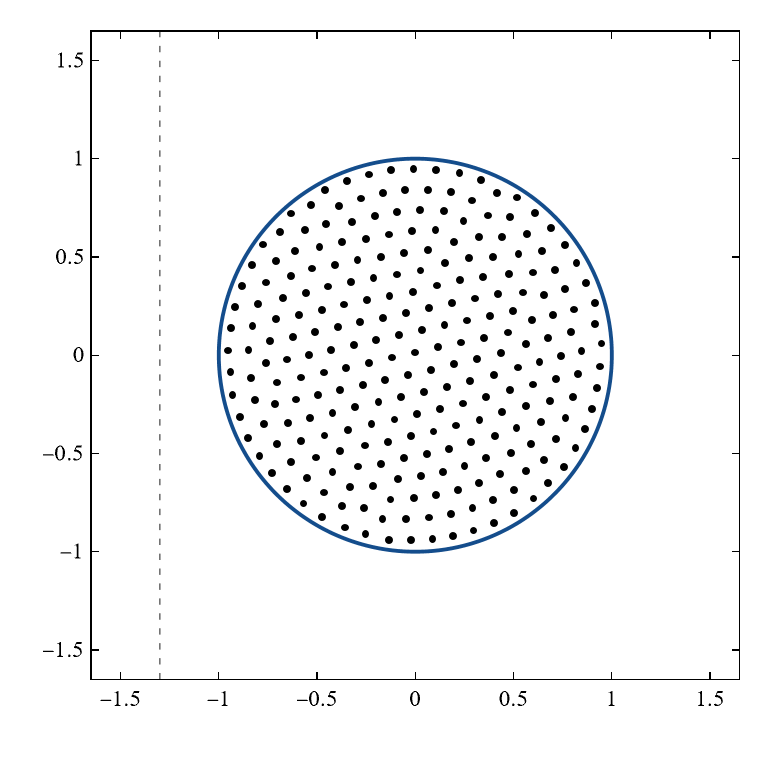}
		\end{center}
		\subcaption{$a=-1.3, t=1$}
	\end{subfigure}	 
	\begin{subfigure}{0.32\textwidth}
		\begin{center}	
			\includegraphics[width=\textwidth]{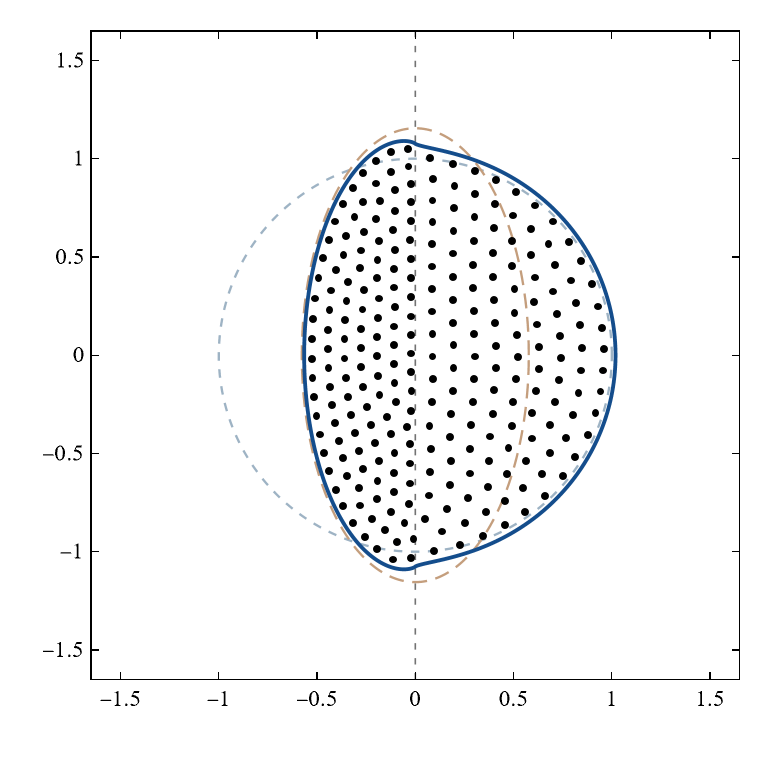}
		\end{center}
		\subcaption{$a=0, t=1$}
	\end{subfigure}	 
    	\begin{subfigure}{0.32\textwidth}
		\begin{center}	
			\includegraphics[width=\textwidth]{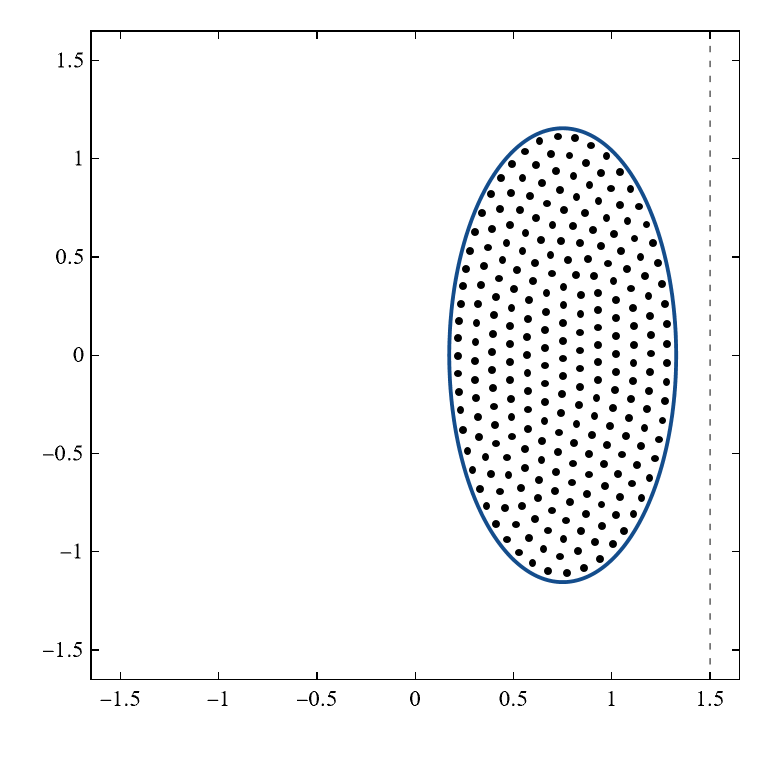}
		\end{center}
		\subcaption{$a=1.5, t=1$}
	\end{subfigure}	 

       	\begin{subfigure}{0.32\textwidth}
		\begin{center}	
			\includegraphics[width=\textwidth]{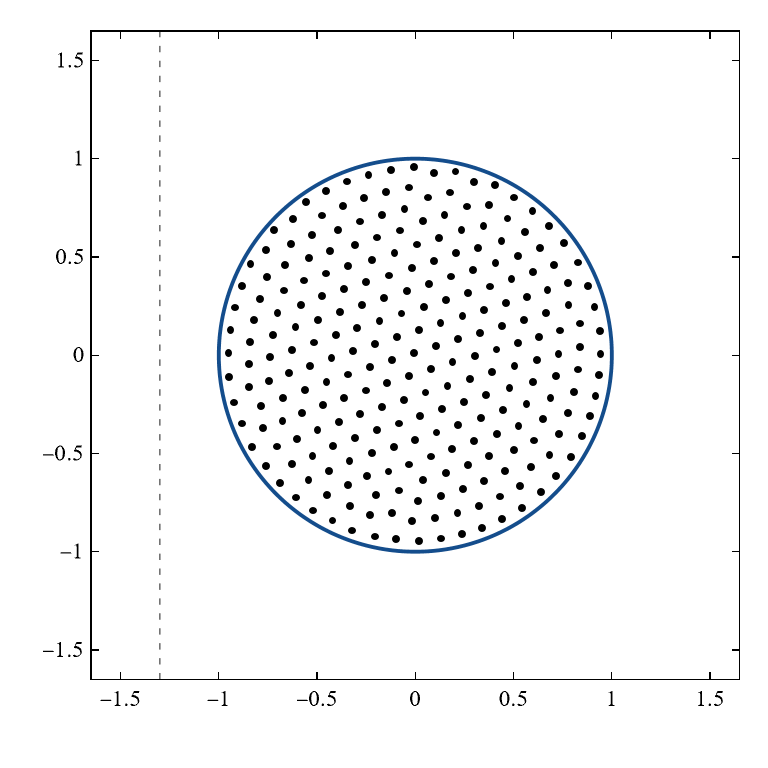}
		\end{center}
		\subcaption{$a=-1.3, t=5$}
	\end{subfigure}	 
	\begin{subfigure}{0.32\textwidth}
		\begin{center}	
			\includegraphics[width=\textwidth]{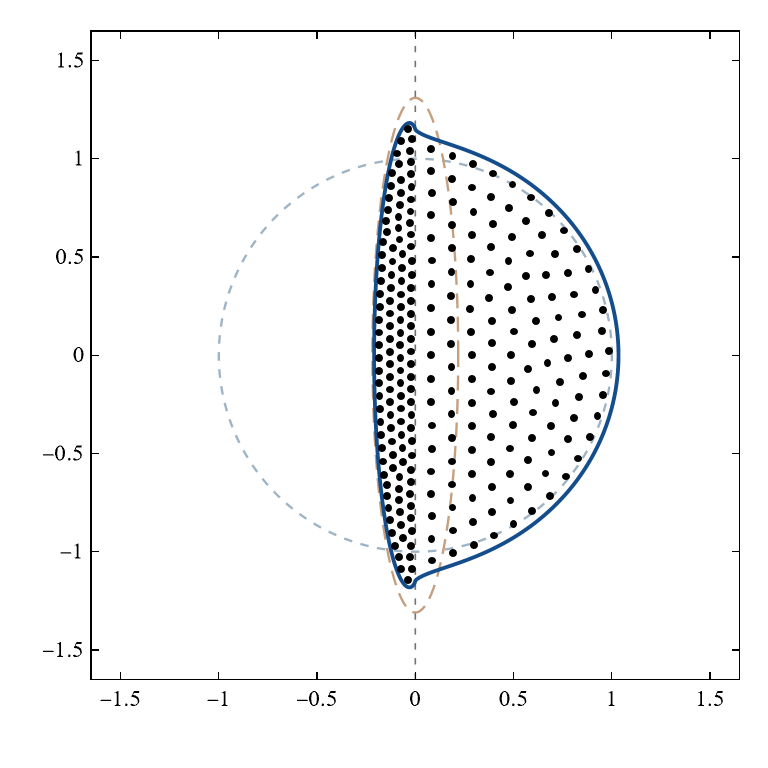}
		\end{center}
		\subcaption{$a=0, t=5$}
	\end{subfigure}	 
    	\begin{subfigure}{0.32\textwidth}
		\begin{center}	
			\includegraphics[width=\textwidth]{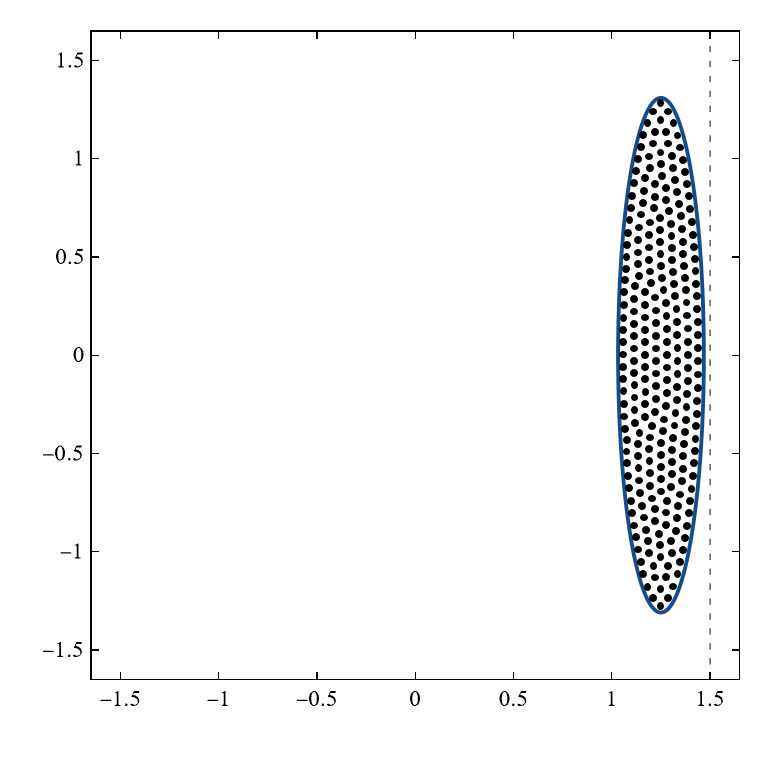}
		\end{center}
		\subcaption{$a=1.5, t=5$}
	\end{subfigure}	 
	\caption{Numerical illustration of Proposition~\ref{prop:regularised} with $t=1$ (top row) and $t=5$ (bottom row). The columns show the circular, mixed and elliptic regimes from left to right. Black dots represent numerically computed Fekete points, solid blue curves show the theoretical droplet boundaries in Proposition~\ref{prop:regularised}, and vertical dashed lines mark the interface $x=a$. In panels \textup{(B)} and \textup{(E)}, the light blue and orange dashed curves show the reference droplets for the quadratic potentials $|z|^2$ and $|z|^2+t(x-a)^2$, respectively. Increasing $t$ compresses the part of the droplet to the left of the interface towards $x=a$, illustrating the approach to the hard-wall limit.}
\label{Fig_droplet regularised}
\end{figure}

As previously mentioned, the main difficulty in proving Theorem~\ref{thm:hard-wall} lies in determining simultaneously the free boundary of the two-dimensional droplet and the density of the singular component supported on the hard wall.
Our approach is to introduce a suitable \textit{regularisation} of the external potential\footnote{The idea of introducing a regularised potential
originated from discussions with Aron Wennman and Alon Nishry.}
and first solve the resulting equilibrium problem, whose droplet admits an explicit conformal parametrisation.
We then recover the constrained equilibrium measure through a degenerate limit, in which the singular component on the wall emerges from the collapse of part of the planar measure; see Figure~\ref{Fig_droplet regularised}.

A similar idea of obtaining a singular measure as a degenerate limit of planar measures appears in \cite{AB23,BCM26}.
In those settings, however, the limiting measure is entirely one-dimensional, corresponding to equilibrium measures for Hermitian or unitary random matrix models.
In the present setting, only part of the planar mass collapses onto the wall, leading to the more intricate situation in which planar and singular components coexist.

The crucial step in the present approach is the choice of regularisation.
While there are in principle many ways to regularise the hard-wall potential, the key is to identify one for which the associated droplet admits an explicit geometric description.
This constitutes another important distinction from \cite{AB23,BCM26}, where the planar equilibrium measures arise naturally from the underlying random matrix models, namely the elliptic Ginibre and truncated unitary ensembles in their respective non-degenerate regimes.
In this sense, the appropriate planar approximation is already built into the problem.
In contrast, no such approximation is given a priori in the present setting, and the challenge is to construct a regularisation that both captures the hard-wall constraint in the limit and retains the explicit solvability of the planar equilibrium problem.

To this end, for $t\ge 0$, we introduce the regularised potential defined by
\begin{equation}\label{def of Q_t}
\begin{split} 
Q_{t,a}(x+iy)&:=x^2+y^2+
\begin{cases}
t(a-x)^2 & \textup{if } x<a,
\smallskip 
\\
0 & \textup{if } x\ge a.
\end{cases} 
\end{split}
\end{equation}
Here the parameter $t$ controls the strength of the confinement to the half-plane $x\ge a$.
In particular, we have 
\begin{equation}
\lim_{t \to \infty}Q_{t,a} = Q_a, 
\end{equation}
pointwise, where $Q_a$ is defined in \eqref{def of Q_a}.
For each finite $t$, we have $Q_{t,a}\in C^{1,1}(\C)$, with its gradient continuous across the line $x=a$.
Moreover, with the convention $\Delta=\partial\bar\partial$, we have
\begin{equation} \label{density of regularised msr}
\Delta Q_{t,a}(x+iy)
=\mathbbm{1}_{\{x>a\}}
+\frac{1}{1-\lambda}\mathbbm{1}_{\{x<a\}}
\qquad\textup{a.e.},
\end{equation}
where we have introduced the parameter
\begin{equation}\label{def of tau}
\lambda:=\frac{t}{t+2} \in [0,1).
\end{equation}
The interpretation of \eqref{density of regularised msr} is as follows.
The additional quadratic term in \eqref{def of Q_t} penalises particles lying in the half-plane $x<a$, making this region increasingly unfavourable as $t$ grows.
At the same time, the quadratic nature of this term increases the equilibrium density in the portion of the droplet lying to the left of $x=a$.
As $t\to\infty$, this region shrinks towards the line $x=a$, while its density diverges, giving rise to the singular component of the constrained equilibrium measure supported on the hard wall.

In fact, the choice of the regularised potential \eqref{def of Q_t} is the key ingredient of the present approach.
It not only provides a natural approximation of the hard-wall constraint, but, crucially, its piecewise quadratic structure allows the associated equilibrium measure to be determined explicitly.

In Proposition~\ref{prop:regularised}, we explicitly solve the equilibrium measure problem for the regularised potential \eqref{def of Q_t}; see Figure~\ref{Fig_droplet regularised}. 
The constrained equilibrium measure in Theorem~\ref{thm:hard-wall} is then recovered in the limit $t\to\infty$; see Lemma~\ref{lem:regularised-limit}. 
More precisely, the right portion of the regularised droplet converges to $D_a$ in \eqref{def of D_a}, while the left portion collapses onto the hard wall.
The latter has width of order $1-\lambda$ and density $1/(1-\lambda)$ with respect to $d A$, and its rescaled horizontal slice widths yield precisely the singular density $\rho_a$.

\begin{rem}[Extensions and further directions]
The regularisation strategy employed in this work is not specific to the present setting.
For instance, one may replace the quadratic potential $|z|^2$ by a more general external field $V$ or consider confinement to domains other than a half-plane, such as a strip.
In either case, the underlying idea of approximating the hard-wall potential by a suitably chosen regularised potential remains applicable.
The main challenge, however, is to identify a regularisation that renders the associated planar equilibrium problem amenable to explicit analysis.

A particularly natural extension for which the one-sided quadratic regularisation is expected to remain effective is the anisotropic quadratic potential
\begin{equation}\label{def of gen quad potential}
V(x+iy)=(c_0x)^2+(c_1y)^2,
\qquad c_0,c_1>0,
\end{equation}
which, with an appropriate choice of the coefficients, corresponds to the complex elliptic Ginibre ensemble; see \cite[Section~2.3]{BF25}.
Analogous confinement transitions in this setting have been discussed in \cite[Remark~13]{BFMS26}.
Although the corresponding calculations are expected to be more involved, the quadratic structure of \eqref{def of gen quad potential} suggests that the regularised equilibrium problem may still admit an explicit solution, from which one could recover the constrained equilibrium measure and compute the associated large deviation rate function.

This extension is particularly interesting in view of the qualitative difference between confinement phenomena in one and two dimensions.
Unlike the two-dimensional Coulomb gas, the one-dimensional logarithmic gas does not exhibit the type of confinement transition described above.
More generally, within the framework of Riesz gases, the occurrence of such transitions is closely related to the long-range nature of the interaction; see \cite{BLY26}.
Since the complex elliptic Ginibre ensemble interpolates between the Ginibre ensemble and the Gaussian unitary ensemble, it provides a natural framework for investigating how the confinement transition and the associated singular mass accumulation on the hard wall disappear as one approaches the Hermitian limit.
It would be particularly interesting to understand this dimensional crossover quantitatively, both at the level of the constrained equilibrium measure and at the level of the associated large deviation rate function, the latter connecting with the known results for extreme eigenvalues of Gaussian ensembles; see e.g. \cite{DM06,DM08,BG97}.
We will address these questions in a subsequent paper. 
\end{rem}

\subsection*{Plan of the paper}
The rest of this paper is organised as follows.
In Section~\ref{sec:conformal}, we introduce the regularised equilibrium problem and derive its explicit solution using the Euler--Lagrange conditions and conformal mapping techniques.
In Section~\ref{Section_proof of main}, we complete the proofs of the main results, Theorems~\ref{thm:energy-ldp} and~\ref{thm:hard-wall}, together with their corollaries.

\section{Regularised equilibrium measure} \label{sec:conformal}

In this section, we determine the equilibrium measure associated with the potential $Q_{t,a}$ in \eqref{def of Q_t}. 
 
Throughout this section, $t<\infty$, $\lambda$ is given by \eqref{def of tau}, and subscripts $t$ distinguish the auxiliary parameters from these limiting parameters.

\subsection{Statement of the equilibrium measure} 

For $-1<a<\sqrt{1+\lambda}$, let $\alpha_t\in(0,\pi)$ and $R_t>0$ be determined by
\begin{equation}\label{def of alpha_t and R_t}
\begin{split}
a =R_t\biggl(\Bigl(1+\lambda-\frac{\lambda \alpha_t}{\pi}\Bigr)\cos\alpha_t+\frac{\lambda}{\pi}\sin\alpha_t\biggr), \qquad R_t= \sqrt{ \frac{\pi}{ \pi(1+\lambda)-\lambda \alpha_t+\lambda \sin \alpha_t \cos \alpha_t } }. 
\end{split}
\end{equation}
Note that when $\lambda \to 1$, these recover \eqref{def of alpha and R}. 

We mention that \eqref{def of alpha_t and R_t} uniquely determines the parameters. Indeed, with $R_t$ given by the second equation in \eqref{def of alpha_t and R_t}, we have 
\begin{equation}\label{parameter-monotonicity}
\frac{da}{d\alpha_t}=-R_t^3\sin\alpha_t\biggl[\Bigl(1+\frac{\lambda(\pi-\alpha_t)}{\pi}\Bigr)^2-\frac{\lambda^2\sin^2\alpha_t}{\pi^2}\biggr]<0.
\end{equation}
Also, the endpoint values are $a=\sqrt{1+\lambda}$ at $\alpha_t=0$ and $a=-1$ at $\alpha_t=\pi$. 
%At $\lambda=1$, the change of variables $q=\cos\alpha$ gives
%\[ \frac{da}{dq}=\frac{R^3}{\pi^2}\bigl((2\pi-\arccos q)^2-(1-q^2)\bigr)>0. \]
%Together with $a(-1)=-1$ and $a(1)=\sqrt{2}$, this proves the bijectivity asserted after \eqref{def of R and a}. In fact, $a'(-1)=1$ and $a'(1)=\sqrt{2}$, with derivatives understood as one-sided limits. 

For $0\leq\theta\leq\pi$, define
\begin{equation}\label{def of X_t and Y_t}
\begin{split}
X_t(\theta)&:=a+R_t\biggl((1-\lambda)(\cos\theta-\cos\alpha_t)+\lambda(\cos\theta-\cos\alpha_t)_+\biggr),\\
Y_t(\theta)&:=R_t\biggl[\Bigl(1+\lambda-\frac{\lambda\alpha_t}{\pi}\Bigr)\sin\theta-\frac{\lambda}{\pi}(\cos\theta-\cos\alpha_t)\log\Big|\frac{\sin((\theta+\alpha_t)/2)}{\sin((\theta-\alpha_t)/2)}\Big|\biggr].
\end{split}
\end{equation}
Here $v_+:=\max\{v,0\}$, and the product containing the logarithm is understood by continuity at $\theta=\alpha_t$.

The following proposition provides an explicit description of the equilibrium measure associated with $Q_{t,a}$ and constitutes the main ingredient in the proof of Theorem~\ref{thm:hard-wall}. 

\begin{prop}[Equilibrium measure for the regularised potential]\label{prop:regularised}
Let $t\geq0$ and $\lambda=t/(t+2)$. Let $\mu_{Q_{t,a}}$ be the equilibrium measure associated with the potential $Q_{t,a}$ in \eqref{def of Q_t}. Then we have the following.
\begin{itemize}
    \item[\textup{(i)}] \emph{(Circular regime)} If $a\leq-1$, then we have 
    \begin{equation}
    d\mu_{Q_{t,a}}=\mathbbm{1}_{\D}\,dA. 
    \end{equation} 
    %\smallskip 
   \item[\textup{(ii)}] \emph{(Elliptic regime)} If $a\geq\sqrt{1+\lambda}$, then we have 
    \begin{equation} \label{eq msr for elliptic regime}
    d\mu_{Q_{t,a}}=\frac{1}{1-\lambda}\mathbbm{1}_{S_{Q_{t,a}}}\,dA, 
    \end{equation}
     where $S_{Q_{t,a}}$ is the closed ellipse 
\begin{equation} \label{def of ellipse for elliptic regime}
S_{Q_{t,a}}
=\biggl\{ x+iy\in\C:
\frac{1+\lambda}{(1-\lambda)^2}
\Bigl(x-\frac{2\lambda a}{1+\lambda}\Bigr)^2
+\frac{y^2}{1+\lambda}\leq 1
\biggr\}.
\end{equation}
 \item[\textup{(iii)}] \emph{(Mixed regime)} If $-1<a<\sqrt{1+\lambda}$, then we have  
 \begin{equation}\label{regular-measure}
d\mu_{Q_{t,a}}(z)=\mathbbm{1}_{S_{Q_{t,a}}}(z)\biggl(\mathbbm{1}_{\{x>a\}}+\frac{1}{1-\lambda}\mathbbm{1}_{\{x<a\}}\biggr)dA(z),
\end{equation}
where $S_{Q_{t,a}}$ is the closure of the interior of the Jordan curve parametrised by $X_t(\theta)\pm iY_t(\theta)$ for $0\leq\theta\leq\pi$. Here, $X_t$ and $Y_t$ are given by \eqref{def of X_t and Y_t}. 
\end{itemize}
\end{prop}

In fact, only the mixed regime (iii) of Proposition~\ref{prop:regularised} is needed for the proof of Theorem~\ref{thm:hard-wall}.
The circular and elliptic regimes (i) and (ii) can instead be used to recover the previously known results of \cite{ASZ14}, namely the circular law for $a\leq-1$ and the semicircle law \eqref{ASZ semicircle} for $a\geq\sqrt{2}$, respectively.
%For completeness, we also include the proofs of these two regimes, which are relatively straightforward. 

\begin{rem}[Circular and elliptic regimes] \label{rem:circular and elliptic laws} 
There is a natural intuitive explanation for the emergence of the classical circular and elliptic laws in Proposition~\ref{prop:regularised} (i) and (ii).
To see this, note that $Q_{t,a}$ in \eqref{def of Q_t} can be written as
\begin{equation}\label{def of Q_t v2}
Q_{t,a}(z)=
\begin{cases}
Q^{\rm e}_{t,a}(z), & \textup{if }\re z<a,\\[2pt]
Q^{\rm c}(z), & \textup{if }\re z\geq a,
\end{cases}
\end{equation}
where the two quadratic potentials, defined on all of $\C$, are
\begin{equation}\label{def of quadratic potentials}
\begin{split}
Q^{\rm c}(x+iy)
:=x^2+y^2,
\qquad
Q^{\rm e}_{t,a}(x+iy)
:=(1+t)\Bigl(x-\frac{at}{1+t}\Bigr)^2
+y^2+\frac{a^2t}{1+t}.
\end{split}
\end{equation}

%The equilibrium measure for $Q^{\rm c}$ is the circular law.
On the other hand, for $A,B>0$, it is well known that the equilibrium measure associated with the potential $Ax^2+By^2$ is given by 
\begin{equation} \label{def of elliptic law}
\frac{A+B}{2} \mathbbm{1}_{E_{\mathsf{a}, \mathsf{b} } } \,dA, \qquad E_{ \mathsf{a},\mathsf{b}  }= \bigg\{ x+iy \in \C: \Big(\frac{x}{ \mathsf{a} }\Big)^2+ \Big(\frac{y}{ \mathsf{b} } \Big)^2 \le 1  \bigg\},
\end{equation}
where 
\begin{equation}
\mathsf{a}=\sqrt{\frac{2B}{A(A+B)}}, \qquad \mathsf{b}= \sqrt{\frac{2A}{B(A+B)}};
\end{equation} 
see e.g. \cite{LR16,By24}. 
%An additive constant does not affect the equilibrium measure, while replacing $x$ by $x-c$ translates its support by $c$.

Applying \eqref{def of elliptic law} with $A=1+t$ and $B=1$, we find
that the equilibrium measure for $Q^{\rm e}_{t,a}$ is given by \eqref{eq msr for elliptic regime}. 
Thus, the first two cases of Proposition~\ref{prop:regularised}
recover the equilibrium measures for $Q^{\rm c}$ and
$Q^{\rm e}_{t,a}$, respectively.
In each of these regimes, the equilibrium support lies
entirely in the half-plane where $Q_{t,a}$ agrees with the
corresponding quadratic potential.
\end{rem}

\begin{rem}[Geometric interpretation of the thresholds]
\label{rem:geometric thresholds}
The thresholds in Proposition~\ref{prop:regularised}
arise naturally from the geometry of the two quadratic
droplets described in Remark~\ref{rem:circular and elliptic laws}.
For the circular law, the unit disc lies entirely in
$\{\re z\geq a\}$ if and only if $a\leq-1$.
In this case, $Q_{t,a}=Q^{\rm c}$ on the unit disc and
$Q_{t,a}\geq Q^{\rm c}$ throughout $\C$, so the circular law
remains the equilibrium measure for $Q_{t,a}$.

For the shifted elliptic law, the corresponding geometric
condition is that $E_{t,a}$ lie entirely in $\{\re z\leq a\}$.
Since its rightmost point is the sum of its centre and
horizontal semiaxis, this condition is equivalent to
\begin{equation}\label{eq:elliptic threshold}
\frac{2\lambda a}{1+\lambda}
+\frac{1-\lambda}{\sqrt{1+\lambda}}
\leq a
\quad \textup{i.e.} \quad
a\geq\sqrt{1+\lambda}.
\end{equation}
At $a=\sqrt{1+\lambda}$, the ellipse is tangent to the
interface $\re z=a$ at its rightmost point.
For larger $a$, it lies strictly to the left of the
interface, whereas for smaller $a$, it extends into
the region where $Q_{t,a}=Q^{\rm c}$.
This explains the geometric origin of the threshold
$a=\sqrt{1+\lambda}$; Proposition~\ref{prop:regularised} (ii) confirms that the shifted elliptic law is indeed the equilibrium measure throughout this regime.

For $t>0$, the intermediate regime
$-1<a<\sqrt{1+\lambda}$ is therefore the regime in which
neither quadratic droplet lies entirely in its corresponding
half-plane, and both pieces of the potential contribute
to the equilibrium configuration.
When $t=0$, the two quadratic potentials coincide,
and the equilibrium measure is the circular law
for every $a\in\R$.
\end{rem}

For a compactly supported positive measure $\mu$, write
\begin{equation} \label{def of Cmu and Ft}
C_\mu(z):=\int_\C\frac{d\mu(w)}{z-w},
\qquad
F_t(z):=\int_\C\log\frac{1}{|z-w|^2}\,d\mu(w)+Q_{t,a}(z).
\end{equation} 
To identify $\mu$ as the equilibrium measure, it suffices to show that it has total mass one and satisfies the Euler--Lagrange conditions
\begin{equation} \label{EL condition for Qt}
F_t \begin{cases}
=\ell_t\quad&\text{on }\operatorname{supp}\mu, 
\smallskip 
\\
\geq\ell_t\quad&\text{on }\C, 
\end{cases} 
\end{equation} 
for some constant $\ell_t \equiv \ell_{t,a}$; see \cite{ST97}. 

 Recall that, if $S$ is the closure of a bounded Jordan domain, its normalised exterior conformal map is the unique conformal map $f:\C\sm\overline\D\to\C\sm S$ satisfying
\[
f(w)=rw+c+O(w^{-1}),
\qquad w\to\infty,
\qquad r>0,\quad c\in\C.
\]
The normalised exterior conformal map will play a key role in the proof below.  

\subsection{Proof in the circular and elliptic regimes} 
We first prove parts (i) and (ii) of Proposition~\ref{prop:regularised},
which follow directly from the classical elliptic law
\eqref{def of elliptic law}.

\begin{proof}[Proof of Proposition~\ref{prop:regularised} (i) and (ii)]
Suppose first that $a\leq-1$.
The Euler--Lagrange conditions for the standard circular law give
\begin{equation}\label{EL condition for circular law}
\int_\D \log\frac{1}{|z-w|^2}\,dA(w)+|z|^2
\begin{cases}
=1, & \textup{if }z\in\overline\D,\\
\geq 1, & \textup{if }z\in\C\sm\overline\D,
\end{cases}
\end{equation} 
see e.g. \cite[Lemma~2.6]{By24}. 
Since $a\leq-1$, the definition \eqref{def of Q_t} implies that $Q_{t,a}=|z|^2$ on $\overline\D$ and $Q_{t,a}\geq|z|^2$ throughout $\C$.
Replacing $|z|^2$ by $Q_{t,a}$ in \eqref{EL condition for circular law} therefore preserves both the equality on $\overline\D$ and the inequality outside it.
Thus \eqref{EL condition for Qt} holds, proving the assertion in the circular regime.

Next, suppose that $a\geq\sqrt{1+\lambda}$.
Let $E$ be the ellipse in \eqref{def of ellipse for elliptic regime} and set
\[
d\mu(z)=\frac{1}{1-\lambda}\mathbbm{1}_E(z)\,dA(z).
\]
As discussed in Remark~\ref{rem:circular and elliptic laws}, especially by \eqref{def of elliptic law}, $\mu$ is the equilibrium measure for the potential $|z|^2+t(x-a)^2$.
Consequently, for some constant $c\in\R$,
\begin{equation}\label{EL condition for elliptic law}
\int_E\log\frac{1}{|z-w|^2}\,d\mu(w)+|z|^2+t(x-a)^2
\begin{cases}
=c, & \textup{if }z\in E,\\
\geq c, & \textup{if }z\in\C\sm E,
\end{cases}
\end{equation}
where $z=x+iy$. (In fact, the constant $c$ can also be computed explicitly;
see e.g. \cite[Proposition~VI.1]{MAD24}. However, its value will not be needed below.)

As discussed in Remark~\ref{rem:geometric thresholds}, the condition $a\geq\sqrt{1+\lambda}$ ensures that $E\subset\{x\leq a\}$.
Moreover, $Q_{t,a}$ coincides with the quadratic potential in \eqref{EL condition for elliptic law} throughout the half-plane $\{x\leq a\}$.
Therefore, the function \(F_t\) defined in \eqref{def of Cmu and Ft}, which in the present setting takes the form
\[
F_t(z):=\int_E \log\frac{1}{|z-w|^2}\,d\mu(w)+Q_{t,a}(z),
\]
satisfies 
\begin{align*}
F_t \begin{cases}
=c &\text{on }E, 
\smallskip 
\\
\geq c &\text{on } \{x\leq a\}.
\end{cases} 
\end{align*} 
It therefore remains to verify the inequality \(F_t\geq c\) in the region \(x>a\), where \(Q_{t,a}(z)=|z|^2\).

We first note that for an ellipse
\[
K:=\biggl\{x+iy\in\C:
\frac{x^2}{\mathsf{A}^2}+\frac{y^2}{\mathsf{B}^2}\leq 1
\biggr\},
\qquad \mathsf{A},\mathsf{B}>0,
\]
by  \cite[Lemma~2.4]{By24}, we have 
\begin{equation} \label{eq: Cauchy for ellipse}
\int_K\frac{dA(\zeta)}{z-\zeta}
= \frac{2\mathsf{A}\mathsf{B}}{\mathsf{A}^2-\mathsf{B}^2}
\bigl(z-\sqrt{z^2-\mathsf{A}^2+\mathsf{B}^2}\bigr), \qquad z \in \C \sm K. 
\end{equation}  
Here the square root is chosen so that
$\sqrt{z^2-\mathsf{A}^2+\mathsf{B}^2}\sim z$
as $z\to\infty$, and the case $\mathsf{A}=\mathsf{B}$
is understood by continuity.

On the other hand, the normalised exterior conformal map of $K$ is given by the Joukowsky transform
\[
F(w)=\frac{\mathsf{A}+\mathsf{B}}{2}w
+\frac{\mathsf{A}-\mathsf{B}}{2w},
\qquad |w|>1,
\]
which maps $\C\sm\overline\D$ conformally onto $\C\sm K$.
Since
\[
F(w)-\sqrt{F(w)^2-\mathsf{A}^2+\mathsf{B}^2}
=\frac{\mathsf{A}-\mathsf{B}}{w},
\]
it follows from \eqref{eq: Cauchy for ellipse} that 
\begin{equation} \label{eq: Cauchy for ellipse conformal}
\int_K\frac{dA(\zeta)}{F(w)-\zeta}
=\frac{2\mathsf{A}\mathsf{B}}{\mathsf{A}+\mathsf{B}}\frac1w,
\qquad |w|>1.
\end{equation} 

We now consider the normalised conformal map $f_t:\C\sm\overline\D\to\C\sm E$ given by 
\[
f_t(w)=\frac{2\lambda a}{1+\lambda}
+\frac{w-\lambda w^{-1}}{\sqrt{1+\lambda}},
\qquad |w|>1.
\]  
Then by applying \eqref{eq: Cauchy for ellipse conformal} with
\[
\mathsf{A}=\frac{1-\lambda}{\sqrt{1+\lambda}},
\qquad \mathsf{B}=\sqrt{1+\lambda},
%\qquad \frac{2AB}{A+B}=(1-\lambda)\sqrt{1+\lambda},
\]
we obtain 
\[
C_\mu(f_t(w))
=\frac{1}{1-\lambda}\int_E\frac{dA(\zeta)}{f_t(w)-\zeta}
=\frac{\sqrt{1+\lambda}}{w},
\qquad |w|>1.
\]
Then it follows that
\begin{equation} \label{eq: Cauchy estimate ellipse}
|C_\mu(z)|\leq\sqrt{1+\lambda},
\qquad z\in\C\sm E.
\end{equation} 

Since $\{x>a\}$ lies outside $E$, by \eqref{eq: Cauchy estimate ellipse}, we obtain
\[
\pa_xF_t(x+iy)
=2x-2\re C_\mu(x+iy)
\geq2\bigl(x-\sqrt{1+\lambda}\bigr)>0,
\qquad x>a.
\]
Integrating horizontally from $a+iy$, where the variational inequality already holds, yields
\[
F_t(x+iy)\geq F_t(a+iy)\geq c.
\]
Therefore, \eqref{EL condition for Qt} holds throughout $\C$, completing the proof in the elliptic regime.
\end{proof}

\subsection{Proof in the mixed regime}

We now turn to the mixed regime. 
We first establish some geometric properties of the droplet described in Proposition~\ref{prop:regularised}~(iii) and derive an estimate for its exterior conformal map, both of which will be used in the subsequent proof.

Recall that $X_t$ and $Y_t$ are given by \eqref{def of X_t and Y_t}. We extend $X_t$ evenly to $[-\pi,\pi]$ and define %its exterior Schwarz integral by
\begin{equation}\label{def of H_t}
H_t(w):=\frac{1}{2\pi}\int_{-\pi}^{\pi}\frac{w+e^{iv}}{w-e^{iv}} X_t(v)\,dv,
\qquad |w|>1.
\end{equation}  
Using this, we define 
\begin{equation}\label{schwarz-map}
f_t(w):=R_t\Big(w-\frac{1}{w}\Big)+H_t(w).
\end{equation} 
Then we have the following. 
%We show that $f_t$ is the normalised exterior conformal map of the droplet in Proposition~\ref{prop:regularised}(iii).

\begin{lem}%[Geometry of the candidate droplet]
\label{lem:regularised-map}
Suppose that $-1<a<\sqrt{1+\lambda}$, and let $f_t$ be defined by \eqref{schwarz-map}. Then the following hold.
\begin{itemize}
    \item[\textup{(i)}] The function $f_t$ admits the explicit representation
\begin{equation}\label{def of f_t}
\begin{split}
f_t(w)
&=R_tw+c_t+\lambda R_t\biggl(
\frac{\alpha_t/\pi-1}{w}-\frac{\sin\alpha_t}{\pi}
\biggr) +\frac{\lambda R_t}{2\pi i}
\bigl(w+w^{-1}-2\cos\alpha_t\bigr)
\log\frac{w-e^{-i\alpha_t}}{w-e^{i\alpha_t}},
\end{split}
\end{equation}  
where 
\begin{equation} \label{def of c_t} 
c_t:= 2\lambda R_t\biggl(
\Bigl(1-\frac{\alpha_t}{\pi}\Bigr)\cos\alpha_t
+\frac{\sin\alpha_t}{\pi}
\biggr).
\end{equation} 
\item[\textup{(ii)}] The boundary values of $f_t$ satisfy
\begin{equation}\label{boundary of f_t}
f_t(e^{i\theta})=X_t(\theta)+iY_t(\theta),
\qquad 0\leq\theta\leq\pi,
\end{equation}
where $X_t$ and $Y_t$ are given by \eqref{def of X_t and Y_t}.
This curve, together with its reflection across the real axis, forms a Jordan curve.
If $S$ denotes the compact region enclosed by this curve, then
$f_t$ is the normalised exterior conformal map from
$\C\sm\overline\D$ onto $\C\sm S$.
\end{itemize}
\end{lem}

\begin{proof} 

We first show \eqref{def of f_t}. For this, by \eqref{schwarz-map}, it suffices to show that 
\begin{equation} \label{ev of H_t}
\begin{split}
H_t(w)
&=c_t+\frac{R_t}{w}
\biggl(1-\lambda+\frac{\lambda\alpha_t}{\pi}\biggr)
-\frac{\lambda R_t\sin\alpha_t}{\pi} +\frac{\lambda R_t}{2\pi i}
\bigl(w+w^{-1}-2\cos\alpha_t\bigr)
\log\frac{w-e^{-i\alpha_t}}{w-e^{i\alpha_t}}.
\end{split}
\end{equation}    

Note that for $|w|>1$, we have the uniformly convergent expansion
\begin{equation} \label{eq: Fourier exp}
\frac{w+e^{iv}}{w-e^{iv}}
=1+2\sum_{n=1}^{\infty}\frac{e^{inv}}{w^n}.
\end{equation} 
Since $X_t$ is even, 
%we have 
%\[
%\int_{-\pi}^{\pi}X_t(v)\sin(nv)\,dv=0, \qquad n\geq1.
%\]
%Thus, 
it follows from \eqref{def of H_t} and \eqref{eq: Fourier exp} that 
\begin{equation}\label{eq:H_t Fourier representation}
H_t(w)
=\frac{1}{2\pi}\int_{-\pi}^{\pi}X_t(v)\,dv
+\sum_{n=1}^{\infty}\frac{1}{w^n}
\biggl(\frac{1}{\pi}\int_{-\pi}^{\pi}
X_t(v)\cos(nv)\,dv\biggr).
\end{equation} 

%To compute these coefficients, we use \eqref{def of X_t and Y_t} to write \[ X_t(\theta) =a-(1-\lambda)R_t\cos\alpha_t +(1-\lambda)R_t\cos\theta +\lambda R_t(\cos\theta-\cos\alpha_t)_+. \]
In order to evaluate the summand in \eqref{eq:H_t Fourier representation}, notice that the function $(\cos\theta-\cos\alpha_t)_+$ appearing in the definition \eqref{def of X_t and Y_t} of $X_t$ is even and
vanishes for $\alpha_t\leq|\theta|\leq\pi$. 
In addition, we have 
\begin{equation}\label{eq:positive part cosine expansion}
(\cos\theta-\cos\alpha_t)_+
=\frac{\sin\alpha_t-\alpha_t\cos\alpha_t}{\pi}
+\sum_{n=1}^{\infty}b_{n,t}\cos(n\theta).
\end{equation}
%Indeed, its mean is \[ \frac{1}{2\pi}\int_{-\pi}^{\pi} (\cos v-\cos\alpha_t)_+\,dv =\frac{1}{\pi}\int_0^{\alpha_t} (\cos v-\cos\alpha_t)\,dv =\frac{\sin\alpha_t-\alpha_t\cos\alpha_t}{\pi}, \]
Here, $b_{n,t}$ can be evaluated as 
\[
\begin{split}
b_{n,t}
&=\frac{2}{\pi}\int_0^{\alpha_t}
(\cos v-\cos\alpha_t)\cos(nv)\,dv
=\frac{1}{\pi}\int_0^{\alpha_t}
\bigl(
\cos((n-1)v)+\cos((n+1)v)
-2\cos\alpha_t\cos(nv)
\bigr)\,dv,
\end{split}
\]
which gives 
\begin{equation} \label{ev for bnt}
b_{n,t}=\frac{1}{\pi}\biggl(
\frac{\sin((n-1)\alpha_t)}{n-1}
+\frac{\sin((n+1)\alpha_t)}{n+1}
-\frac{2\cos\alpha_t\sin(n\alpha_t)}{n}
\biggr).
\end{equation}
Here, the first quotient is interpreted as $\alpha_t$ when $n=1$. 
%Since $(\cos\theta-\cos\alpha_t)_+$ is continuous and piecewise smooth, with only finitely many jumps in its derivative, integration by parts gives $b_{n,t}=O(n^{-2})$. Consequently, \eqref{eq:positive part cosine expansion} converges absolutely and uniformly. 
Then by using \eqref{def of alpha_t and R_t}, \eqref{def of X_t and Y_t}, \eqref{eq:H_t Fourier representation} and \eqref{eq:positive part cosine expansion}, we obtain 
\begin{equation}\label{eq:H_t Laurent series}
H_t(w)
=c_t+\frac{(1-\lambda)R_t}{w}
+\lambda R_t\sum_{n=1}^{\infty}\frac{b_{n,t}}{w^n}.
\end{equation}

To sum the series in \eqref{eq:H_t Laurent series}, we use the identity
\begin{equation}\label{eq:logarithmic sine series}
\sum_{n=1}^{\infty}\frac{\sin(n\alpha_t)}{nw^n}
=\frac{1}{2i}
\log\frac{w-e^{-i\alpha_t}}{w-e^{i\alpha_t}},
\qquad |w|>1,
\end{equation}
which follows by expanding $\log(1-e^{-i\alpha_t}/w)$ and $\log(1-e^{i\alpha_t}/w)$. 
Here, the logarithm is the analytic branch on $|w|>1$ that tends to zero at infinity.
Shifting the summation indices, we find 
\begin{align*}
\sum_{n=1}^{\infty}
\frac{\sin((n-1)\alpha_t)}{(n-1)w^n}
&=\frac{\alpha_t}{w}
+\frac{1}{w}\sum_{n=1}^{\infty}
\frac{\sin(n\alpha_t)}{nw^n} =\frac{\alpha_t}{w}
+\frac{1}{2iw}
\log\frac{w-e^{-i\alpha_t}}{w-e^{i\alpha_t}}, 
\\
\sum_{n=1}^{\infty}
\frac{\sin((n+1)\alpha_t)}{(n+1)w^n}
&=w\sum_{n=1}^{\infty}
\frac{\sin(n\alpha_t)}{nw^n}-\sin\alpha_t =\frac{w}{2i}
\log\frac{w-e^{-i\alpha_t}}{w-e^{i\alpha_t}}
-\sin\alpha_t.
\end{align*}  
Combining these identities with \eqref{ev for bnt}, we obtain
\begin{equation}\label{eq:resummed cosine coefficients}
\begin{split}
\sum_{n=1}^{\infty}\frac{b_{n,t}}{w^n}
&=\frac{\alpha_t}{\pi w}-\frac{\sin\alpha_t}{\pi} +\frac{w+w^{-1}-2\cos\alpha_t}{2\pi i}
\log\frac{w-e^{-i\alpha_t}}{w-e^{i\alpha_t}}.
\end{split}
\end{equation}
Substituting into \eqref{eq:H_t Laurent series} gives \eqref{ev of H_t}. Therefore the desired identity \eqref{def of f_t} follows.  

\medskip 

Next, we show \eqref{boundary of f_t}.  
%Recall that $b_{n,t}$ is given by \eqref{ev for bnt}. 
Note that since $b_{n,t}=O(n^{-2})$, the Laurent series in \eqref{eq:H_t Laurent series} converges absolutely and uniformly on $|w|\geq1$.
Thus $H_t$, and hence $f_t$, extends continuously to $\T$. 
For $r>1$, taking the real part in \eqref{def of H_t} gives
\[
\re H_t(re^{i\theta})
=\frac{1}{2\pi}\int_{-\pi}^{\pi}
\frac{r^2-1}{r^2-2r\cos(\theta-v)+1}X_t(v)\,dv.
\]
The kernel is the Poisson kernel with parameter $r^{-1}$.
Since $X_t$ is continuous, the integral converges to $X_t(\theta)$ as $r\downarrow1$.
Furthermore, since $R_t(e^{i\theta}-e^{-i\theta})$ is purely imaginary, by \eqref{schwarz-map}, we have $\re f_t(e^{i\theta})=X_t(\theta).$

For the imaginary part, it follows from \eqref{schwarz-map} and \eqref{eq:H_t Laurent series} that 
\[
\im f_t(e^{i\theta})
=(1+\lambda)R_t\sin\theta-\lambda R_t\sum_{n=1}^{\infty}b_{n,t}\sin(n\theta).
\]
Taking boundary values in \eqref{eq:resummed cosine coefficients}, we obtain
\[
\sum_{n=1}^{\infty}b_{n,t}\sin(n\theta)
=\frac{\alpha_t}{\pi}\sin\theta
+\frac{\cos\theta-\cos\alpha_t}{\pi}
\log\Big| \frac{\sin((\theta+\alpha_t)/2)}{\sin((\theta-\alpha_t)/2)}\Big|.
%\qquad 0<\theta<\pi,\quad \theta\ne\alpha_t.
\]
Combining these identities with \eqref{def of X_t and Y_t} gives $\im f_t(e^{i\theta})=Y_t(\theta)$, which completes the proof of \eqref{boundary of f_t}. 
%The logarithmic product tends to zero as $\theta\to\alpha_t$, so the identity extends by continuity to the whole interval $[0,\pi]$.
%This proves the claimed boundary parametrisation.
%The evenness of $X_t$ also implies \[ H_t(\bar w)=\overline{H_t(w)}, \qquad f_t(\bar w)=\overline{f_t(w)}, \] so the boundary values on the lower semicircle are obtained by reflection. In particular, $e^{\pm i\alpha_t}$ map to $a\pm iY_t(\alpha_t)$ on the interface.

\medskip 

We now show that the boundary parametrisation \eqref{boundary of f_t} forms a Jordan curve.
Since $\lambda<1$, the function $X_t$ is strictly decreasing on $[0,\pi]$, so each of the curves $X_t(\theta)\pm iY_t(\theta)$ is a simple arc.
Moreover, $Y_t(0)=Y_t(\pi)=0$, and the two endpoints are distinct.
It therefore suffices to show that $Y_t(\theta)>0$ for $0<\theta<\pi$: the interiors of the two arcs then lie in opposite half-planes, so they meet only at their common endpoints and together form a Jordan curve.
In fact, we have the stronger bound
\begin{equation}\label{height-positivity}
Y_t(\theta)\geq R_t\sin\theta>0,
\qquad 0<\theta<\pi.
\end{equation}
For $\lambda=0$, \eqref{def of X_t and Y_t} gives $Y_t(\theta)=R_t\sin\theta$, so \eqref{height-positivity} holds immediately.
For $\lambda>0$ and $\theta\ne\alpha_t$, by \eqref{def of X_t and Y_t}, we have  
\[
\frac{\pi}{\lambda}\Big( \frac{Y_t(\theta)}{R_t}-\sin\theta \Big)
=
(\pi-\alpha_t)\sin\theta
-(\cos\theta-\cos\alpha_t)
\log\Big|\frac{\sin((\theta+\alpha_t)/2)}{\sin((\theta-\alpha_t)/2)}\Big| .
\]
Since $\lambda>0$, to establish  \eqref{height-positivity}, it suffices to show that the right-hand side of this equation is nonnegative. 

For $\alpha_t<\theta<\pi$, the logarithm is positive and
$\cos\theta-\cos\alpha_t<0$, so the bound follows immediately.
For $0<\theta<\alpha_t$, set
\[
v:=\frac{\tan(\theta/2)}{\tan(\alpha_t/2)}\in(0,1).
\]
Then
\[
\frac{\cos\theta-\cos\alpha_t}{\sin\theta}
\log\biggl|
\frac{\sin((\theta+\alpha_t)/2)}
{\sin((\theta-\alpha_t)/2)}
\biggr|
=\sin\alpha_t\,\frac{1-v^2}{v}\operatorname{arctanh}v
\leq\sin\alpha_t,
\]
where we have used
\[
\operatorname{arctanh}v
=\int_0^v\frac{du}{1-u^2}
\leq\frac{v}{1-v^2}.
\]
Since $\sin\alpha_t\leq\pi-\alpha_t$, we obtain the desired
bound \eqref{height-positivity}, with the value at
$\theta=\alpha_t$ following by continuity.
Thus, the curve $X_t(\theta)+iY_t(\theta)$,
$0\leq\theta\leq\pi$, together with its reflection across
the real axis, forms a Jordan curve traversed counterclockwise
by $f_t(e^{i\theta})$, $0\leq\theta\leq2\pi$.

\begin{comment} 
By \eqref{def of f_t}, the boundary parametrisation is smooth except at $\theta=\alpha_t$ and $\theta=2\pi-\alpha_t$, where its derivative has at most logarithmic singularities.
These singularities are integrable, since
\[
\int_0^\ve |\log s|\,ds=\ve(1-\log\ve)<\infty,
\qquad 0<\ve<1.
\]
Together with continuity at the two exceptional points, this gives
\[
\int_0^{2\pi}\abs{\frac{d}{d\theta}f_t(e^{i\theta})}\,d\theta<\infty,
\]
so the curve is rectifiable. 
\end{comment}

It remains to verify that $f_t$ maps the exterior of the unit disc conformally onto $\C\sm S$.
Fix $z\notin\pa S$.
By continuity up to $\T$ and the expansion $f_t(w)=R_tw+O(1)$ at infinity, all preimages of $z$ lie in the annulus $1+\ve<|w|<M$ for sufficiently small $\ve$ and sufficiently large $M$. 
By applying the argument principle to $f_t(w)-z$ on this annulus, it follows that the image of the inner circle, traversed counterclockwise, has winding number $\operatorname{wind}(\pa S,z)$ by continuity up to $\T$.
On the other hand, the image of the outer circle has winding number one, since $f_t(w)=R_tw+O(1)$.
Thus the number of preimages of $z$ in $|w|>1$, counted with multiplicity, is
\[
1-\operatorname{wind}(\pa S,z) = \begin{cases}
1 &\textup{if } z \in S^c, 
\smallskip 
\\
0 &\textup{if } z \in \operatorname{Int} S. 
\end{cases}
\] 
If a point of $|w|>1$ mapped to $\pa S$, the open mapping theorem would imply that the image also contains points in the interior of $S$, which yields a contradiction. 
Consequently, $f_t$ maps $\C\sm\overline\D$ bijectively onto $\C\sm S$. This completes the proof. 
%Since each preimage has multiplicity one, $f_t'$ does not vanish, so the map is conformal.
%Its normalisation follows from \eqref{first-laurent-coefficient} and $R_t>0$. This completes the proof. 
\end{proof}

Next, for later use, we record some basic properties of $f_t$.

\begin{lem} \label{Lem_properties of f_t}
As $w \to \infty$, we have 
%\begin{equation} 
%f_t(w) =R_tw+c_t -\frac{\lambda R_t}{\pi w} (\pi-\alpha_t+\sin\alpha_t\cos\alpha_t) +O(w^{-2}). \end{equation} 
\begin{equation} \label{first-laurent-coefficient}
f_t(w) =R_tw+c_t+\frac{R_t-R_t^{-1}}w +\frac{2\lambda R_t\sin^3\alpha_t}{3\pi w^2} +O(w^{-3}).
\end{equation}
Moreover, for real $|w|>1$,
\begin{equation}\label{real-map-derivative}
f_t'(w)\geq R_t.
\end{equation}  
\end{lem}

\begin{proof} 
The asymptotic behaviour \eqref{first-laurent-coefficient} follows from straightforward computations using \eqref{def of alpha_t and R_t}, \eqref{def of f_t} and \eqref{eq:logarithmic sine series}. Thus it suffices to show \eqref{real-map-derivative}.

Notice that since $X_t$ is even, \eqref{def of H_t} can be rewritten as
\[
H_t(w)=\frac1\pi\int_0^\pi
\frac{w^2-1}{w^2-2w\cos v+1}X_t(v)\,dv,
\qquad w\in\R,\quad |w|>1.
\]
By using 
\[
\pa_w\frac{w^2-1}{w^2-2w\cos v+1}
=-2\pa_v\frac{\sin v}{w^2-2w\cos v+1},
\]
integration by parts gives 
\[
\begin{split}
H_t'(w)
%&=-\frac2\pi\int_0^\pi X_t(v)\, \pa_v\frac{\sin v}{w^2-2w\cos v+1}\,dv 
&=\frac2\pi\int_0^\pi
\frac{X_t'(v)\sin v}{w^2-2w\cos v+1}\,dv. 
\end{split}
\]
%Here the boundary terms at $v=0,\pi$ vanish because $\sin v=0$.
%At $v=\alpha_t$, we apply integration by parts separately on the two intervals; the resulting boundary terms cancel since $X_t$ is continuous. 
Furthermore, by using 
\begin{equation} \label{eq for Xt prime}
X_t'(v)=
\begin{cases}
-R_t\sin v,&\textup{if }0<v<\alpha_t,\\[2pt]
-(1-\lambda)R_t\sin v,&\textup{if } \alpha_t<v<\pi,
\end{cases}
\end{equation}
we have 
\begin{equation}
H_t'(w) = -\frac{2R_t}{\pi}\biggl(
\int_0^{\pi}\frac{\sin^2v}{w^2-2w\cos v+1}\,dv
-\lambda \int_{\alpha_t}^{\pi}\frac{\sin^2v}{w^2-2w\cos v+1}\,dv
\biggr). 
\end{equation}
Since
\[
\int_0^\pi\frac{\sin^2v}{w^2-2w\cos v+1}\,dv
=\frac{\pi}{2w^2},
\]
we obtain
\[
-R_t w^{-2}\leq H_t'(w)\leq0.
\]
Differentiating \eqref{schwarz-map} therefore yields
\[
f_t'(w)=R_t(1+w^{-2})+H_t'(w)\geq R_t,
\]
which completes the proof of \eqref{real-map-derivative}.
\end{proof}

We now prove Proposition~\ref{prop:regularised} (iii).

\begin{proof}[Proof of Proposition~\ref{prop:regularised} (iii)]
As before, it suffices to verify the Euler--Lagrange condition
\eqref{EL condition for Qt}.
For this, let $S$ be the compact region constructed in
Lemma~\ref{lem:regularised-map}, and define
\begin{equation} \label{def of Cauchy}
d\mu(z):=\mathbbm{1}_S(z)\Delta Q_{t,a}(z)\,dA(z),
\qquad
C_\mu(z):=\int_S\frac{d\mu(\zeta)}{z-\zeta}.
\end{equation}
We begin by computing the Cauchy transform $C_\mu$.
Since $\mu$ has bounded density and compact support, $C_\mu$ is continuous on $\C$.
Define
\begin{equation}\label{def of C hat}
\wh C(z):=
\begin{cases}
\bar z+t(x-a)\mathbbm{1}_{\{x<a\}},
& \textup{if }z\in S,\\[2pt]
c_t+R_t(w+w^{-1})-z,
& \textup{if }z=f_t(w),\quad |w|>1,
\end{cases}
\end{equation}
where $x=\re z$.
We claim that $C_\mu=\wh C$ throughout $\C$.

We first show that $\wh C$ is continuous on $\C$.
For this, it suffices to check that the two expressions
in \eqref{def of C hat} agree on $\partial S$.
Write
\begin{equation}
G_t(x):=2x+t(x-a)\mathbbm{1}_{\{x<a\}}.
\end{equation}
By \eqref{def of X_t and Y_t}, we have
\[
X_t(\theta)-a=
\begin{cases}
R_t(\cos\theta-\cos\alpha_t),
&\textup{if } 0\leq\theta\leq\alpha_t,
\\[2pt]
(1-\lambda)R_t(\cos\theta-\cos\alpha_t),
&\textup{if } \alpha_t<\theta\leq\pi.
\end{cases}
\]
Since $1-\lambda>0$, it follows that $X_t(\theta)\geq a$
in the first case and $X_t(\theta)<a$ in the second.
By \eqref{def of tau}, \eqref{def of alpha_t and R_t} and \eqref{def of c_t}, in both cases, we obtain 
\begin{equation} \label{eq:G_t boundary identity}
G_t(X_t(\theta))
=2a+2R_t(\cos\theta-\cos\alpha_t)
=c_t+2R_t\cos\theta.
\end{equation} 
Consequently, for
$z=f_t(e^{\pm i\theta})=X_t(\theta)\pm iY_t(\theta)$
on $\partial S$, we have
\[
\bar z+t(x-a)\mathbbm{1}_{\{x<a\}}
=G_t(X_t(\theta))-z
=c_t+2R_t\cos\theta-z,
\]
which agrees with the boundary value of the exterior
expression in \eqref{def of C hat}.
%Since both expressions are continuous up to the boundary,
Therefore, $\wh C$ is continuous on $\C$.

Note that by \eqref{def of Q_t}, we have
\begin{equation} \label{deri of Q_t}
\pa Q_{t,a}(z)=\bar z+t(x-a)\mathbbm{1}_{\{x<a\}}.
\end{equation}
By \eqref{def of X_t and Y_t}, the boundary $\partial S$ is piecewise smooth and rectifiable.
Thus, integrating by parts on either side of $\partial S$ and of the interface $x=a$, the boundary contributions cancel by the continuity of $\wh C$.
Together with the distributional identity for the Cauchy kernel, this gives
\begin{equation} \label{eq: distri identity C Chat}
\bp\wh C=\bp C_\mu=\mathbbm{1}_S\Delta Q_{t,a}
\end{equation}
in the sense of distributions on $\C$.
Moreover, \eqref{first-laurent-coefficient} and \eqref{def of alpha_t and R_t} imply that
\[
\wh C(f_t(w))
=\frac{1}{R_t w}+O(w^{-2})
=\frac{1}{f_t(w)}+O(w^{-2}),
\qquad w\to\infty.
\]
On the other hand, since $\mu$ has compact support,
\begin{align*}
C_\mu(z)=\frac{\mu(\C)}{z}+O(z^{-2}),
\qquad z\to\infty.
\end{align*}
By Weyl's lemma, the distributional identity \eqref{eq: distri identity C Chat} implies that $\wh C-C_\mu$ is entire.
Since this difference tends to zero at infinity, it follows from Liouville's theorem that $\wh C=C_\mu$. In particular, we have shown that
\begin{equation}\label{cauchy-map-relation}
f_t(w)+C_\mu(f_t(w))
=c_t+R_t(w+w^{-1}),
\qquad |w|>1.
\end{equation}
Furthermore, by comparing the coefficients of $z^{-1}$, we have
$\mu(\C)=1$.
%We have therefore shown that $\mu$ is a probability measure

\medskip 

We now verify the Euler--Lagrange conditions \eqref{EL condition for Qt}.
Set
\[
F_t(z):=\int_S\log\frac{1}{|z-\zeta|^2}\,d\mu(\zeta)+Q_{t,a}(z).
\]
By \eqref{def of C hat} and \eqref{deri of Q_t}, we have 
\[
\pa F_t=\pa Q_{t,a}-C_\mu=0
\]
in the interior of $S$.
Since this interior is connected and $F_t$ is continuous, there is a constant $\ell_t\in\R$ such that
\[
F_t(z)=\ell_t,\qquad z\in S.
\]
It remains to prove the inequality $F_t \ge \ell_t$ outside $S$.
We first establish it on the real axis and then extend it along vertical lines.

For $x\in\R\sm S$, write $x=f_t(w)$ with
$w\in(-\infty,-1)\cup(1,\infty)$.
Using \eqref{cauchy-map-relation}, we obtain
\begin{equation} \label{eq for pax F_t(x)}
\pa_xF_t(x)
=2\Bigl(G_t(f_t(w))-c_t-R_t(w+w^{-1})\Bigr).
\end{equation} 
By \eqref{real-map-derivative} and $G_t'\geq2$ almost everywhere, we have
\[
\begin{split}
\frac{d}{dw}
\Bigl(G_t(f_t(w))-c_t-R_t(w+w^{-1})\Bigr) \geq R_t(1+w^{-2})>0
\end{split}
\]
almost everywhere on these intervals.

By the boundary parametrisation in Lemma~\ref{lem:regularised-map}, we have $f_t(1)=X_t(0)$ and $f_t(-1)=X_t(\pi)$.
Evaluating \eqref{eq:G_t boundary identity} at $\theta=0$ and $\theta=\pi$ therefore gives
\[
\begin{split}
G_t(f_t(1))-c_t-2R_t
&=G_t(X_t(0))-c_t-2R_t=0,
\\
G_t(f_t(-1))-c_t+2R_t
&=G_t(X_t(\pi))-c_t+2R_t=0.
\end{split}
\]
Thus, the right-hand side of \eqref{eq for pax F_t(x)} vanishes at both $w=\pm1$.
Since it is strictly increasing on each real exterior interval, it is positive for $w>1$ and negative for $w<-1$.
Consequently, $\pa_xF_t(x)>0$ for $x>f_t(1)$ and $\pa_xF_t(x)<0$ for $x<f_t(-1)$.
In other words, $F_t$ increases as one moves away from either real endpoint of $S$ into the exterior.
Together with $F_t=\ell_t$ on $S$, this proves
\[
F_t(x)\geq\ell_t,\qquad x\in\R.
\]

Now let $z=f_t(w)$ be an exterior point in the upper half-plane.
Reflection symmetry and univalence imply $\im w>0$.
Since $\pa_yQ_{t,a}=2y$, the identity \eqref{cauchy-map-relation} gives
\begin{equation}\label{vertical-monotonicity}
\pa_yF_t(z)
=2\im\bigl(z+C_\mu(z)\bigr)
=2R_t\im w\,(1-|w|^{-2})>0.
\end{equation}
By Lemma~\ref{lem:regularised-map}, the upper boundary of $S$ is a graph over its real projection.
If $x$ lies in this projection, an exterior point above $S$ is reached by moving vertically from the upper boundary, where $F_t=\ell_t$.
Otherwise, it is reached by moving vertically from the real axis, where we have already proved $F_t\geq\ell_t$.
Integrating \eqref{vertical-monotonicity} therefore proves the inequality throughout the upper half-plane.
Reflection gives the same conclusion in the lower half-plane.

Thus $\mu$ satisfies \eqref{EL condition for Qt}, which completes the proof. 
\end{proof}

%\newpage
\section{Proof of main results} \label{Section_proof of main}

In this section, we prove our main results.
In Subsection~\ref{sec:hard-limit}, we establish Theorem~\ref{thm:hard-wall} by taking the degenerate limit of the regularised equilibrium measure in Proposition~\ref{prop:regularised}, established in the previous section.
In Subsection~\ref{subsec:energy}, we compute the corresponding equilibrium energy and prove Theorem~\ref{thm:energy-ldp}.
Finally, in Subsection~\ref{subsec:corollaries}, we prove the corollaries concerning the geometric properties of the equilibrium measure.

\subsection{Proof of Theorem~\ref{thm:hard-wall}}\label{sec:hard-limit}

In this subsection, we prove Theorem~\ref{thm:hard-wall}
by first identifying the weak limit of the regularised
equilibrium measures as $t\to\infty$ and then establishing
its equilibrium property through the energy minimisation
principle.

We begin by recording the properties of the function $Y$ in \eqref{def of Y}; see Figure~\ref{Fig_graphY}.  %needed to identify the singular component of the limit.

\begin{lem}%[Properties of the height function]
\label{lem:height-properties}
Fix $q\in(-1,1)$, and let $Y$ be defined by \eqref{def of Y}.
Then $Y''(u)<0$ for $-1<u<q$, and there is a unique
$u_m\in(-1,q)$ such that $Y'(u_m)=0$.
The function $Y$ is strictly increasing on $[-1,u_m]$
and strictly decreasing on $[u_m,q]$, with
\[
Y(-1)=0<Y(q)=y_c<Y(u_m)=b.
\]
In particular, the inverse branches in \eqref{def of u pm}
are well defined.
\end{lem}

\begin{proof}
Recall from \eqref{def of alpha angular variable} that we write $\alpha=\arccos q$. 
By differentiating \eqref{def of Y}, we obtain
\begin{equation}\label{height-derivative}
Y'(u)
=
\frac R\pi\biggl[
\frac{\sqrt{1-q^2}-(2\pi-\alpha)u}{\sqrt{1-u^2}}
-\log
\frac{1-qu+\sqrt{(1-q^2)(1-u^2)}}{|u-q|}
\biggr],
\qquad -1<u<1,\quad u\ne q.
\end{equation}
On $(-1,q)$, a further differentiation gives
\begin{equation}\label{height-concavity}
Y''(u)
=
\frac R\pi\biggl[
\frac{u\sqrt{1-q^2}-(2\pi-\alpha)}{(1-u^2)^{3/2}}
+\frac{\sqrt{1-q^2}}{(u-q)\sqrt{1-u^2}}
\biggr]<0.
\end{equation}
Indeed, the first term is negative since $u\sqrt{1-q^2}<1<2\pi-\alpha$, and the second is negative since $u<q$.
Moreover, by \eqref{height-derivative}, we have 
\[
Y'(u)\to+\infty\quad\textup{as }u\downarrow-1,
\qquad
Y'(u)\to-\infty\quad\textup{as }u\uparrow q.
\]
Thus $Y'$ has exactly one zero $u_m\in(-1,q)$,
and the asserted monotonicity follows.

Finally, evaluating \eqref{def of Y} at the endpoints gives
\[
Y(-1)=0,
\qquad
Y(q)=\frac R\pi(2\pi-\alpha)\sqrt{1-q^2}=y_c>0.
\]
Since $Y$ decreases strictly on $[u_m,q]$, we have
$b=Y(u_m)>y_c$.
The ranges of its increasing and decreasing restrictions
are therefore $[0,b]$ and $[y_c,b]$, respectively,
which justifies the inverse branches in \eqref{def of u pm}.
\end{proof}

We now turn to the weak limit of the regularised equilibrium
measures.
The key idea in the following lemma is to recover the singular component of the limiting equilibrium measure from the collapsing part of the regularised droplet. 
This is closely related to the cross-section method developed in \cite{AB23} for almost-Hermitian ensembles and used more recently in \cite{BCM26} for the weak non-unitarity limit of the truncated unitary ensemble. 
The underlying principle is that, as a planar droplet collapses onto a curve, its density diverges while its width shrinks, and the combined contribution determines the limiting one-dimensional density. 
In the present setting, the left portion of the regularised droplet has horizontal width of order $1-\lambda$ and density $1/(1-\lambda)$. These two factors compensate each other, and integrating the planar density along horizontal cross-sections yields precisely the singular density $\rho_a$ on the hard wall. The following lemma makes this limiting procedure rigorous.

\begin{lem}\label{lem:regularised-limit}
Fix $a\in(-1,\sqrt{2})$.
As $t\to\infty$, the equilibrium measures $\mu_{Q_{t,a}}$
converge weakly to the probability measure $\mu_a$ given
by the right-hand side of \eqref{hard-measure}.
In other words, for every bounded continuous function
$\varphi:\C\to\R$, we have
\begin{equation} \label{conv of measure in lemma}
\lim_{t\to\infty}\int_\C\varphi(z)\,d\mu_{Q_{t,a}}(z)
=
\int_{D_a}\varphi(z)\,dA(z)
+\int_{-b}^b\varphi(a+iy)\rho_a(y)\,dy,
\end{equation} 
where $D_a$ and $\rho_a$ are given in \eqref{def of D_a} and \eqref{def of rho_a}, respectively. 
%Here the support of $\varphi$ may intersect the hard wall $\{\re z=a\}$. 
\end{lem}

\begin{proof}
For all sufficiently large $t$, we have $-1<a<\sqrt{1+\lambda}$, so one can apply Proposition~\ref{prop:regularised} (iii).
First, we recall that by  \eqref{def of alpha and R} and \eqref{def of alpha_t and R_t}, we have $\alpha_t \to \alpha$ and $R_t \to R$ as $\lambda \to 1$.  
%Indeed, the endpoint values exclude $0$ and $\pi$ as subsequential limits of $\alpha_t$, and the strict monotonicity in \eqref{parameter-monotonicity} remains valid at $\lambda=1$. Thus every subsequential limit equals $\alpha$.
%In particular, $q=\cos\alpha$ is the parameter in \eqref{def of R and a}.

We first establish the uniform convergence of the boundary
parametrisations.
For $0\leq\theta\leq\pi$, the definition \eqref{def of Y} gives
\begin{equation}\label{def of angular Y}
Y(\cos\theta)
=\frac R\pi\biggl[
(2\pi-\alpha)\sin\theta
-(\cos\theta-\cos\alpha)
\log\Big|
\frac{\sin((\theta+\alpha)/2)}
{\sin((\theta-\alpha)/2)}
\Big|
\biggr].
\end{equation}
Here we have used
\[
\Big|
\frac{\sin((\theta+\alpha)/2)}
{\sin((\theta-\alpha)/2)}
\Big|
=
\frac{1-\cos\alpha\cos\theta+\sin\alpha\sin\theta}
{|\cos\theta-\cos\alpha|},
\qquad \theta\ne\alpha.
\]
%The logarithmic product in \eqref{def of angular Y} extends continuously to $\theta=\alpha$, since its vanishing factor cancels the logarithmic singularity.
%This extension is also jointly continuous in $\theta$ and $\alpha$ near the diagonal.
Consequently, \eqref{def of X_t and Y_t} implies the uniform convergence
\begin{equation} \label{Xt Yt uniform conv}
X_t(\theta)\to a+R(\cos\theta-q)_+,
\qquad
Y_t(\theta)\to Y(\cos\theta),
\qquad 0\leq\theta\leq\pi.
\end{equation} 
In particular, the droplets $S_{Q_{t,a}}$ lie in a common compact
set for all sufficiently large $t$.

We next identify the limiting measure through its cross-sections.
As previously mentioned, the singular component is recovered by combining the shrinking horizontal width of the left portion of the droplet with its diverging planar density.

To make this explicit, we first integrate along the vertical sections parametrised by $x=X_t(\theta)$.
For every bounded continuous function $\varphi:\C\to\R$, we split the integral at the interface $\re z=a$.
By \eqref{regular-measure}, we have 
\[
\int_\C\varphi(z)\,d\mu_{Q_{t,a}}(z)
=
\int_{S_{Q_{t,a}}\cap\{\re z>a\}}\varphi(z)\,dA(z)
+\frac{1}{1-\lambda}
\int_{S_{Q_{t,a}}\cap\{\re z<a\}}\varphi(z)\,dA(z).
\]
Since $X_t(\alpha_t)=a$ and $X_t$ is strictly decreasing,
the substitution $x=X_t(\theta)$, together with
\eqref{eq for Xt prime}, gives
\[
\begin{aligned}
\int_{S_{Q_{t,a}}\cap\{\re z>a\}}\varphi(z)\,dA(z)
%&= \frac1\pi \int_0^{\alpha_t} \int_{-Y_t(\theta)}^{Y_t(\theta)} \varphi(X_t(\theta)+iy)\,dy\, \bigl(-X_t'(\theta)\bigr)\,d\theta\\
&=
\frac{R_t}{\pi}
\int_0^{\alpha_t}
\int_{-Y_t(\theta)}^{Y_t(\theta)}
\varphi(X_t(\theta)+iy)\,dy\,\sin\theta\,d\theta
\end{aligned}
\]
and
\[
\begin{aligned}
\frac{1}{1-\lambda}
\int_{S_{Q_{t,a}}\cap\{\re z<a\}}\varphi(z)\,dA(z)
%&= \frac{1}{\pi(1-\lambda)} \int_{\alpha_t}^{\pi} \int_{-Y_t(\theta)}^{Y_t(\theta)} \varphi(X_t(\theta)+iy)\,dy\, \bigl(-X_t'(\theta)\bigr)\,d\theta\\
&=
\frac{ R_t}{\pi }
\int_{\alpha_t}^{\pi}
\int_{-Y_t(\theta)}^{Y_t(\theta)}
\varphi(X_t(\theta)+iy)\,dy\,\sin\theta\,d\theta.
\end{aligned}
\]
Combining the above, we have 
\begin{equation}\label{regularised-slice-formula}
\int_\C\varphi(z)\,d\mu_{Q_{t,a}}(z)
=
\frac{R_t}{\pi}
\int_0^\pi
\int_{-Y_t(\theta)}^{Y_t(\theta)}
\varphi(X_t(\theta)+iy)\,dy\,\sin\theta\,d\theta.
\end{equation}
Now substituting $u=\cos\theta$ and using \eqref{Xt Yt uniform conv}, we obtain
\begin{equation}\label{limiting-slice-formula}
\lim_{t\to\infty}\int_\C\varphi(z)\,d\mu_{Q_{t,a}}(z)
=
\frac R\pi
\int_{-1}^1
\int_{-Y(u)}^{Y(u)}
\varphi(a+R(u-q)_++iy)\,dy\,du.
\end{equation}
The right-hand side defines a positive measure of total
mass one, as follows by taking $\varphi=1$.

By splitting the integral at $u=q$, the right-hand side of \eqref{limiting-slice-formula} is given by 
\begin{align} \label{limiting measure seperated}
\frac R\pi\int_q^1 \int_{-Y(u)}^{Y(u)} \varphi(a+R(u-q)+iy)\,dy\,du + \frac R\pi\int_{-1}^q \int_{-Y(u)}^{Y(u)} \varphi(a+iy)\,dy\,du.
\end{align} 
For the first term of \eqref{limiting measure seperated}, the change of variables $x=a+R(u-q)$, and the definition \eqref{def of D_a} of $D_a$, we have 
\[
\frac R\pi\int_q^1
\int_{-Y(u)}^{Y(u)}
\varphi(a+R(u-q)+iy)\,dy\,du
=
\int_{D_a}\varphi(z)\,dA(z),
\]
which identifies the planar component in \eqref{conv of measure in lemma}. 

For the second term of \eqref{limiting measure seperated}, notice that since the real coordinate is fixed at $a$, this contribution is supported on the hard wall.
Applying Fubini's theorem, we have
\[
\begin{aligned}
&\frac R\pi\int_{-1}^q
\int_{-Y(u)}^{Y(u)}
\varphi(a+iy)\,dy\,du =
\int_\R\varphi(a+iy)
\biggl[
\frac R\pi
\int_{-1}^q\mathbbm{1}_{\{|y|<Y(u)\}}\,du
\biggr]\,dy.
\end{aligned}
\]
Therefore, in order to show \eqref{conv of measure in lemma}, it remains to show that 
\begin{equation}
\int_\R\varphi(a+iy)
\biggl[
\frac R\pi
\int_{-1}^q\mathbbm{1}_{\{|y|<Y(u)\}}\,du
\biggr]\,dy = \int_{-b}^b\varphi(a+iy)\rho_a(y)\,dy. 
\end{equation}
Furthermore by \eqref{def of rho_a}, it suffices to show that the horizontal cross-sections are therefore given by
\begin{equation} \label{eq: horizontal cross sections ev}
\{u\in(-1,q):|y|<Y(u)\}
=
\begin{cases}
(u_-(|y|),q),
&\textup{if }0\leq|y|\leq y_c,\\[2pt]
(u_-(|y|),u_+(|y|)),
&\textup{if }y_c<|y|<b,\\[2pt]
\varnothing,
&\textup{if }|y|\geq b.
\end{cases}
\end{equation}   

By Lemma~\ref{lem:height-properties}, $Y$ increases strictly from $0$ to $b$ on $[-1,u_m]$ and decreases strictly from $b$ to $y_c$ on $[u_m,q]$; cf. Figure~\ref{Fig_graphY}. 
Then \eqref{eq: horizontal cross sections ev} follows from the monotonicity property of $Y$ in Lemma~\ref{lem:height-properties} and the definition \eqref{def of u pm} of $u_\pm$.  
To be more precise, if $0\leq|y|\leq y_c$, then $Y(u)>|y|$ throughout $[u_m,q)$, while on the increasing branch this inequality holds precisely when $u>u_-(|y|)$.
Therefore, we have 
\begin{align*}
\{u\in(-1,q):|y|<Y(u)\} =(u_-(|y|),u_m]\cup(u_m,q)=  (u_-(|y|),q). 
\end{align*} 
On the other hand, if $y_c<|y|<b$, the level $|y|$ is attained once on
each monotone branch, at $u_-(|y|)$ and $u_+(|y|)$.
Consequently,
\begin{align*}
\{u\in(-1,q):|y|<Y(u)\} = (u_-(|y|),u_m]\cup(u_m,u_+(|y|)) =(u_-(|y|),u_+(|y|)).
\end{align*} 
Finally, if $|y|\geq b$, then $Y(u)\leq b\leq|y|$ for every $u\in[-1,q]$, so the cross-section is empty.
This proves \eqref{eq: horizontal cross sections ev}. 
\end{proof}

We now identify the limiting measure as the constrained
equilibrium measure by passing to the limit in the energy
minimisation principle.

\begin{proof}[Proof of Theorem~\ref{thm:hard-wall}]
Fix $a\in(-1,\sqrt{2})$, and let $\mu_a$ be the probability
measure in Lemma~\ref{lem:regularised-limit}.
It remains to show that $\mu_a=\mu_{Q_a}$.

Let $\nu$ be an arbitrary probability measure supported in
$\{\re z\geq a\}$ with finite weighted energy.
In particular, $\nu$ may have a singular component on
the hard wall. 
Recall that $Q_{t,a}$ and $Q_a$ are given in \eqref{def of Q_t} and \eqref{def of Q_a}, respectively. 
Note that by Proposition~\ref{prop:regularised}, we have 
$$
I_{Q_{t,a}}[\mu_{Q_{t,a}}] \leq I_{Q_{t,a}}[\nu]. 
$$
On the other hand, since $Q_{t,a}\geq|z|^2$ on $\C$ and $Q_{t,a}=Q_a$ on $\{ \re z \ge a\}$, we have 
\[
I_{|z|^2}[\mu_{Q_{t,a}}]
\leq I_{Q_{t,a}}[\mu_{Q_{t,a}}], \qquad  I_{Q_{t,a}}[\nu]
=I_{Q_a}[\nu].
\]
Combining the above, we have 
\begin{equation} \label{energy comparison v1}
I_{|z|^2}[\mu_{Q_{t,a}}] \le I_{Q_a}[\nu]. 
\end{equation}

By Lemma~\ref{lem:regularised-limit}, the measures $\mu_{Q_{t,a}}$ converge weakly to $\mu_a$.
Moreover, the uniform convergence of the boundary parametrisations established in its proof implies that the droplets $S_{Q_{t,a}}$ are contained in a fixed compact subset of $\C$ for all sufficiently large $t$. 
Since the logarithmic kernel is bounded below in this compact set and lower semicontinuous on this set, we have
\[
\int_{\C^2}\log\frac1{|z-w|}\,d\mu_a(z) \, d\mu_a(w)
\leq
\liminf_{t\to\infty} \int_{\C^2}\log\frac1{|z-w|}
\,d\mu_{Q_{t,a}}(z) \, d\mu_{Q_{t,a}}(w).
\]
On the other hand, since $|z|^2$ is continuous and bounded on the common compact support, we have 
\[
\lim_{t\to\infty}\int_\C |z|^2\,d\mu_{Q_{t,a}}(z)
=
\int_\C |z|^2\,d\mu_a(z).
\]
Combining these two relations with \eqref{energy comparison v1}, we obtain
\[
I_{|z|^2}[\mu_a] \leq\liminf_{t\to\infty}I_{|z|^2}[\mu_{Q_{t,a}}]
\leq I_{Q_a}[\nu].
\]
Furthermore notice that since $\mu_a$ is supported in $\{\re z\geq a\}$, we have $I_{Q_a}[\mu_a]
=I_{|z|^2}[\mu_a]$. Therefore, we obtain 
\begin{equation} \label{energy comparison v2}
I_{Q_a}[\mu_a] \le I_{Q_a}[\nu].
\end{equation}
Since $\nu$ was arbitrary, \eqref{energy comparison v2} implies that the measure $\mu_a$ minimises the constrained energy $I_{Q_a}$.
Then by the uniqueness of the equilibrium measure, it follows that $\mu_a=\mu_{Q_a}$, completing the proof.
\end{proof}

\begin{rem}[Comparison with the approach in \cite{BCM26}] \label{Rem_comparison method}
The proof of Theorem~\ref{thm:hard-wall} differs from the approach taken in \cite{BCM26} in an important respect.
In the proof of \cite[Theorem~2.1]{BCM26}, a candidate one-dimensional equilibrium measure is first obtained from a two-dimensional equilibrium measure through a degeneration procedure based on the associated computations of cross-sections; see \cite[Section~5]{BCM26}.
However, the identification of this candidate as the equilibrium measure is established independently, by a direct verification of the Euler--Lagrange conditions in \cite[Section~3]{BCM26}.

In contrast, in the proof of Theorem~\ref{thm:hard-wall}, the regularised equilibrium measures are used not only to construct the candidate limiting measure, but also to establish its equilibrium property through the energy comparison argument given above.
A direct verification of the Euler--Lagrange conditions would also be possible in the present setting, but would require additional computations.
The author acknowledges that the alternative proof based on energy comparison was suggested by the generative AI tool (GPT Astra).
\end{rem}

\begin{comment} 
The same limiting argument recovers the two outer regimes recalled in Section~\ref{sec:results}.
If $a\leq-1$, Proposition~\ref{prop:regularised} (i) gives the circular law for every $t$.
If $a\geq\sqrt{2}$, the ellipses in Proposition~\ref{prop:regularised} (ii) collapse onto the line $x=a$.
Integrating their constant density along a horizontal slice gives
\[
\frac{2}{\pi\sqrt{1+\lambda}}\sqrt{1-\frac{y^2}{1+\lambda}}\,\mathbbm{1}_{\{|y|\leq\sqrt{1+\lambda}\}},
\]
which converges to the semicircle density in \eqref{ASZ semicircle}.
The preceding minimality argument identifies these limits as the corresponding constrained equilibrium measures.
\end{comment}

\subsection{Proof of Theorem~\ref{thm:energy-ldp}}
\label{subsec:energy}

In this subsection, we prove Theorem~\ref{thm:energy-ldp}.
As mentioned earlier, the proof essentially reduces to computing the energy of the equilibrium measure characterised in Theorem~\ref{thm:hard-wall}.

For $a\in(-1,\sqrt{2})$, define
\begin{equation}
F_a(z):=
\int_\C\log\frac1{|z-w|^2}\,d\mu_{Q_a}(w)+|z|^2.
\end{equation}
Then there exists a constant $\ell_a\in\R$ such that
\begin{equation}\label{hard-variational}
F_a(z)
\begin{cases}
=\ell_a,&\textup{if }z\in S_{Q_a},\\[2pt]
\geq\ell_a,&\textup{if }\re z\geq a.
\end{cases}
\end{equation}
Note that the general equilibrium characterisation guarantees these conditions only quasi-everywhere \cite{ST97}. 

To obtain the pointwise statements, we pass to the limit in the regularised Euler--Lagrange conditions \eqref{EL condition for Qt}.
Taking $\phi=\mathbbm{1}_{B(z,r)}$ in the measure representations \eqref{regularised-slice-formula} and \eqref{limiting-slice-formula}, and noting that the vertical cross-sections of a disc of radius $r$ have length at most $2r$, we obtain
\[
\mu_{Q_{t,a}}(B(z,r))\leq\frac{4R_t}{\pi}r,\qquad
\mu_{Q_a}(B(z,r))\leq\frac{4R}{\pi}r.
\]
Since $R_t\to R$, we have $\nu(B(z,r))\leq Cr$ for
$\nu=\mu_{Q_a}$ and $\nu=\mu_{Q_{t,a}}$, uniformly in $z$
and all sufficiently large $t$.
Consequently, by changing the order of integration, we obtain
\[
\int_{|z-w|<r}\log\frac{r}{|z-w|}\,d\nu(w)
=\int_{|z-w|<r}\int_{|z-w|}^r\frac{ds}{s}\,d\nu(w)
=\int_0^r\frac{\nu(B(z,s))}{s}\,ds\leq Cr.
\]
Replacing $\log(1/|z-w|^2)$ by $\log(1/\max\{r,|z-w|\}^2)$ therefore gives an error of at most $2Cr$, uniformly in $z$.
For each fixed $r>0$, the truncated kernels converge uniformly on the common compact support as $z_t\to z$.
Using the weak convergence \eqref{conv of measure in lemma}
and then letting $r\downarrow0$, we obtain
\[
\int_{\C}\log\frac1{|z_t-w|^2}\,d\mu_{Q_{t,a}}(w)
\longrightarrow
\int_{\C}\log\frac1{|z-w|^2}\,d\mu_{Q_a}(w)
\]
whenever $z_t\to z$.
Moreover, by the same weak convergence, for each $z\in S_{Q_a}$,
there exist $z_t\in S_{Q_{t,a}}$ such that $z_t\to z$.
Note that by \eqref{def of X_t and Y_t},
\[
0\leq t(a-\re z_t)_+^2
\leq 4tR_t^2(1-\lambda)^2\to0.
\]
Applying the equality in \eqref{EL condition for Qt} at $z_t$
and passing to the limit, we obtain
\[
\lim_{t\to\infty}\ell_{t,a}
=\int_{\C}\log\frac1{|z-w|^2}\,d\mu_{Q_a}(w)+|z|^2,
\qquad z\in S_{Q_a}.
\]
On the other hand, for each $z$ with $\re z\geq a$,
we have $Q_{t,a}(z)=|z|^2$.
Thus, passing to the limit in the inequality in
\eqref{EL condition for Qt}, we obtain
\[
\int_{\C}\log\frac1{|z-w|^2}\,d\mu_{Q_a}(w)+|z|^2
\geq\lim_{t\to\infty}\ell_{t,a}.
\]
This establishes \eqref{hard-variational} in the pointwise sense and shows that $\ell_{t,a}\to\ell_a$ as $t\to\infty$.

We next compute the modified Robin constant $\ell_a$ in \eqref{hard-variational}. 

\begin{lem}%[Modified Robin constant]
\label{lem:Robin-constant}
Let $a\in(-1,\sqrt{2})$, with $q$ and $R$ given by
\eqref{def of R and a}.
Then we have 
\begin{equation}\label{Robin-constant}
\ell_a=1-2\log R+2a(a-Rq).
\end{equation}
\end{lem}

\begin{proof}

We first work with the regularised equilibrium measure $\mu_{Q_{t,a}}$ and its modified Robin constant $\ell_t$ appearing in \eqref{EL condition for Qt}.
We compute $\ell_t$ and then pass to the limit $t\to\infty$ to determine $\ell_a$.

By Lemma~\ref{lem:regularised-map}, the conformal map
$f_t$ in \eqref{def of f_t} maps the exterior of the
unit disc onto the complement of $S_{Q_{t,a}}$.
Define
\[
h_t(w):=
\int_\C\log\frac1{|f_t(w)-z|^2}\,d\mu_{Q_{t,a}}(z)
+2\log|w|,
\qquad |w|>1.
\]
Since the logarithmic potential of $\mu_{Q_{t,a}}$ is harmonic
outside $S_{Q_{t,a}}$, the function $h_t$ is harmonic in
$|w|>1$ and extends continuously to $\T$.
Moreover, since $f_t(w)=R_tw+O(1)$ as $w\to\infty$
and $\mu_{Q_{t,a}}$ is a probability measure, we have
\[
\lim_{w\to\infty}h_t(w)=-2\log R_t.
\]
Applying the mean-value property to $h_t$ in the exterior
disc, we obtain
\[
\frac1{2\pi}\int_0^{2\pi}
h_t(e^{i\theta})\,d\theta
=-2\log R_t.
\]
On the other hand, since
$f_t(e^{i\theta})\in\partial S_{Q_{t,a}}$, the
Euler--Lagrange equality \eqref{EL condition for Qt}
gives
\[
h_t(e^{i\theta})
=
\int_\C\log\frac1{|f_t(e^{i\theta})-z|^2}
\,d\mu_{Q_{t,a}}(z)
=
\ell_t-Q_{t,a}(f_t(e^{i\theta})).
\]
Combining these two identities, we obtain
\begin{equation}\label{Robin-boundary-average}
\ell_t
=-2\log R_t
+\frac1{2\pi}\int_0^{2\pi}
Q_{t,a}(f_t(e^{i\theta}))\,d\theta.
\end{equation}

We next evaluate the boundary average in
\eqref{Robin-boundary-average}.
For this purpose, we decompose
\begin{equation}\label{Qt bdy integral decomp}
\begin{split}
\int_0^{2\pi}Q_{t,a}(f_t(e^{i\theta}))\,d\theta
&=\int_0^{2\pi}|f_t(e^{i\theta})|^2\,d\theta +\int_0^{2\pi}
\Bigl(Q_{t,a}(f_t(e^{i\theta}))
-|f_t(e^{i\theta})|^2\Bigr)\,d\theta.
\end{split}
\end{equation}
We first show that the second integral in the right-hand side of \eqref{Qt bdy integral decomp} vanishes as
$t\to\infty$.
For this, note that by \eqref{def of Q_t}, we have
\[
Q_{t,a}(z)-|z|^2=
\begin{cases}
t(a-x)^2,&\textup{if }x<a,\\[2pt]
0,&\textup{if }x\geq a.
\end{cases}
\]
To estimate this difference on $S_{Q_{t,a}}$, recall that
$X_t(\alpha_t)=a$ and that $X_t$ is decreasing.
By \eqref{eq for Xt prime}, the horizontal width of the
portion of $S_{Q_{t,a}}$ lying to the left of $x=a$ satisfies
\[
\begin{aligned}
a-X_t(\pi)
&=-\int_{\alpha_t}^{\pi}X_t'(\theta)\,d\theta =(1-\lambda)R_t(1+\cos\alpha_t)
\leq2R_t(1-\lambda).
\end{aligned}
\]
Consequently, for every $z=x+iy\in S_{Q_{t,a}}$, 
\[
0\leq Q_{t,a}(z)-|z|^2
\leq4tR_t^2(1-\lambda)^2 = \frac{16tR_t^2}{(t+2)^2},
\]
where we have used \eqref{def of tau}. 
Thus $Q_{t,a}(z)-|z|^2$ tends to zero uniformly on
$S_{Q_{t,a}}$.
In particular, since
$f_t(\T)=\partial S_{Q_{t,a}}$, we obtain 
\begin{equation} \label{decomposition zero part}
\lim_{t\to\infty}
\int_0^{2\pi}
\Bigl(Q_{t,a}(f_t(e^{i\theta}))
-|f_t(e^{i\theta})|^2\Bigr)\,d\theta=0.
\end{equation} 
Therefore, by \eqref{Qt bdy integral decomp},
it remains to evaluate the limiting boundary average
of $|f_t|^2$.

We express this average in terms of the real boundary
coordinate $X_t$ and the first Laurent coefficients of $f_t$.
By \eqref{first-laurent-coefficient}, we have 
\begin{align*}
f_t(w)^2= R_t^2 w^2 + 2R_t c_t w + c_t^2+2R_t^2-2 +O(w^{-1}), \qquad w \to \infty. 
\end{align*} 
Averaging first over $|w|=r>1$ and then letting $r\downarrow1$, using the continuity of $f_t$ on $\T$, we obtain
\[
\frac1{2\pi}\int_0^{2\pi}
\re\bigl(f_t(e^{i\theta})^2\bigr)\,d\theta
=c_t^2+2R_t^2-2.
\]
On the other hand, by \eqref{boundary of f_t}, we have 
\[
\frac1{2\pi}\int_0^{2\pi}
\bigl(\re f_t(e^{i\theta})\bigr)^2\,d\theta
=\frac1\pi\int_0^\pi X_t(\theta)^2\,d\theta.
\]
Combining these identities with $|f_t|^2=2(\re f_t)^2-\re(f_t^2)$, it follows that 
\begin{equation} \label{ft square eval}
\frac1{2\pi}\int_0^{2\pi}
|f_t(e^{i\theta})|^2\,d\theta
=
\frac2\pi\int_0^\pi X_t(\theta)^2\,d\theta
-c_t^2+2-2R_t^2.
\end{equation} 

%We may now pass to the limit in \eqref{Robin-boundary-average}. 
Note that by \eqref{def of c_t}, \eqref{def of alpha angular variable} and \eqref{def of R and a}, we have
\begin{equation}
c_t \to c:= %2 R \bigg( \Big(1-\frac{\alpha}{\pi}\Big) \cos\alpha +\frac{\sin \alpha}{\pi} \bigg) = 
2(a-Rq), \qquad t \to \infty. 
\end{equation}
Combining \eqref{Robin-boundary-average}, \eqref{Qt bdy integral decomp},
\eqref{decomposition zero part} and \eqref{ft square eval},
and passing to the limit using $\ell_t\to\ell_a$ and the uniform convergence \eqref{Xt Yt uniform conv}, we obtain
\begin{equation} \label{ev of ell a v0}
\ell_a
=-2\log R
+\frac2\pi\int_0^\pi
\bigl(a+R(\cos\theta-q)_+\bigr)^2\,d\theta
-c^2+2-2R^2.
\end{equation}   
By \eqref{def of alpha angular variable}, direct integration gives
\[
\begin{split}
\frac1\pi\int_0^\pi
\bigl(a+R(\cos\theta-q)_+\bigr)^2\,d\theta
%&=a^2 +\frac{2aR}{\pi}(\sin\alpha-\alpha q) +\frac{R^2}{2\pi} \bigl[\alpha-q\sin\alpha -2q(\sin\alpha-\alpha q)\bigr]\\
&=a^2
+\frac{R(2a-Rq)}{\pi}(\sin\alpha-\alpha q)
+\frac{R^2}{2\pi}(\alpha-q\sin\alpha).
\end{split}
\]

To simplify this expression, note that by \eqref{def of R and a}, we have 
\begin{equation}\label{parameter-identity}
aR-q=\frac{R^2\sin^3\alpha}{\pi},
\qquad
R^{-2}=2-\frac{\alpha-q\sin\alpha}{\pi}.
\end{equation}
In particular, using $q^2+\sin^2\alpha=1$ and
$c=2(a-Rq)$, we find
\[
\begin{split}
\frac R\pi(\sin\alpha-\alpha q)
&=Rq(R^{-2}-2)+\frac{R\sin^3\alpha}{\pi}
=a-2Rq=c-a,\\
\frac{R^2}{\pi}(\alpha-q\sin\alpha)
&=2R^2-1.
\end{split}
\]
Using these identities, it follows that 
\[
\begin{split}
\frac2\pi\int_0^\pi
\bigl(a+R(\cos\theta-q)_+\bigr)^2\,d\theta &
=2a^2
+\frac{2R(2a-Rq)}{\pi}(\sin\alpha-\alpha q)
+\frac{R^2}{\pi}(\alpha-q\sin\alpha)
\\
& =2a^2+(2a+c)(c-a)+2R^2-1 =c^2+ac+2R^2-1.
\end{split}
\]
Substituting this into \eqref{ev of ell a v0} yields
\[
\ell_a
=1-2\log R+ac
=1-2\log R+2a(a-Rq),
\]
which proves \eqref{Robin-constant}.
\end{proof}

Next we compute the equilibrium energy using Lemma~\ref{lem:Robin-constant}. 

\begin{prop}[Equilibrium energy]\label{prop:equilibrium-energy}
For any $a\in(-1,\sqrt{2})$, the equilibrium energy
associated with the constrained potential $Q_a$ is given by
\begin{equation}\label{equilibrium-energy}
I_{Q_a}[\mu_{Q_a}]=\frac34+\Phi(a),
\end{equation}
where $\Phi$ is defined in \eqref{def of rate function}.
\end{prop}

\begin{proof}
Note that by \eqref{def of I_Q} and \eqref{hard-variational}, the energy can be expressed as 
\begin{equation}\label{energy-Robin}
I_{Q_a}[\mu_{Q_a}]
=\frac12\biggl(
\ell_a+\int_\C|z|^2\,d\mu_{Q_a}(z)
\biggr).
\end{equation}
In view of Lemma~\ref{lem:Robin-constant}, it remains to evaluate the quadratic moment in \eqref{energy-Robin}.

We first compute the first moment
\[
m_1(a):=\int_\C z\,d\mu_{Q_a}(z) = \int_\C \re z\,d\mu_{Q_a}(z), 
\]
where the identity follows from the reflection symmetry of $\mu_{Q_a}$.  
By \eqref{cauchy-map-relation} and \eqref{first-laurent-coefficient}, we have
\[
C_{\mu_{Q_{t,a}}}(f_t(w))
=\frac1{R_tw}
-\frac{2\lambda R_t\sin^3\alpha_t}{3\pi w^2}
+O(w^{-3}) , 
\]
as $w \to \infty.$
On the other hand, by \eqref{def of Cauchy}, we have
\[
\begin{split}
C_{\mu_{Q_{t,a}}}(f_t(w))
&=\frac1{f_t(w)}
+\frac1{f_t(w)^2}
\int_\C z\,d\mu_{Q_{t,a}}(z)+O(w^{-3})\\
&=\frac1{R_tw}
+\frac1{R_t^2w^2}
\biggl(\int_\C z\,d\mu_{Q_{t,a}}(z)-c_t\biggr)
+O(w^{-3}),
\end{split}
\]
as $w \to \infty.$
Comparing the coefficients of $w^{-2}$, we have
\[
\int_\C z\,d\mu_{Q_{t,a}}(z)
=c_t-\frac{2\lambda R_t^3\sin^3\alpha_t}{3\pi}.
\]
Therefore by taking $t \to \infty,$ we obtain 
\begin{equation}\label{first-moment-map}
m_1(a)=c-\frac{2R^3\sin^3\alpha}{3\pi}= \frac23\bigl((3-R^2)a-2Rq\bigr),
\end{equation} 
Here, the second identity follows from \eqref{parameter-identity} and $c=2(a-Rq)$. 

To compute the quadratic moment, consider the map
\[
T_v(z):=a+v(z-a),\qquad v>0,
\]
and let $\mu_v:=(T_v)_\#\mu_{Q_a}$ be the push-forward
of $\mu_{Q_a}$ under $T_v$.
Since $T_v$ preserves the half-plane $\{\re z\geq a\}$, the measure $\mu_v$ is admissible for the constrained equilibrium problem.

By the definition \eqref{def of I_Q} of the energy, we have
\[
\begin{split}
I_{Q_a}[\mu_v]
&=\int_{\C^2}
\log\frac1{|T_v(z)-T_v(w)|}\,
d\mu_{Q_a}(z)\,d\mu_{Q_a}(w) +\int_\C |T_v(z)|^2\,d\mu_{Q_a}(z)\\
&=I_{Q_a}[\mu_{Q_a}]-\log v +\int_\C
\bigl(|a+v(z-a)|^2-|z|^2\bigr)
\,d\mu_{Q_a}(z).
\end{split}
\]
Since $\mu_{Q_a}$ minimises the constrained energy, the function $v\mapsto I_{Q_a}[\mu_v]$ attains its minimum at $v=1$. Therefore we obtain 
\[
\begin{split}
0
&=\frac{d}{dv}I_{Q_a}[\mu_v]\bigg|_{v=1} =-1+2\int_\C
\bigl(|z|^2-a\re z\bigr)\,
d\mu_{Q_a}(z),
\end{split}
\]
which leads to 
\begin{equation} \label{quadratic moment m1}
\int_\C |z|^2\,d\mu_{Q_a}(z)
=\frac12+a\,m_1(a).
\end{equation} 

Combining \eqref{energy-Robin}, \eqref{first-moment-map}, \eqref{quadratic moment m1} and Lemma~\ref{lem:Robin-constant}, we obtain 
\[
\begin{split}
I_{Q_a}[\mu_{Q_a}]
&=\frac34 -\log R+\frac a2\bigl(c+m_1(a)\bigr) =\frac34 -\log R
+\frac a3\bigl((6-R^2)a-5Rq\bigr),
\end{split}
\]
which gives the desired identity \eqref{equilibrium-energy}. 
\end{proof}

\begin{rem}[Derivative and monotonicity of the rate function]
\label{rem:rate-monotonicity}

A variation of the wall position yields a useful relation between the derivative of the rate function and the first moment of the equilibrium measure.
Recall that $\Phi$ has been extended to all $a\in\R$ in \eqref{def of rate function extended}, so that \eqref{equilibrium-energy} holds for every $a\in\R$.

We apply a translation argument analogous to the scaling
argument used to derive \eqref{quadratic moment m1}.
For $h\in\R$, translating $\mu_{Q_a}$ by $h$ gives
an admissible measure for the wall at $a+h$.
Since the logarithmic interaction is translation
invariant, the minimality of $\mu_{Q_{a+h}}$ gives
\[
I_{Q_{a+h}}[\mu_{Q_{a+h}}]
\leq I_{Q_a}[\mu_{Q_a}]+2h\,m_1(a)+h^2.
\]
Applying the same argument with $a+h$ and $-h$,
and using \eqref{equilibrium-energy}, we obtain
\[
2h\,m_1(a+h)-h^2
\leq\Phi(a+h)-\Phi(a)
\leq2h\,m_1(a)+h^2.
\]
The circular and semicircle laws give $m_1(a)=0$ for $a\leq-1$ and $m_1(a)=a$ for $a\geq\sqrt{2}$, respectively.
These values agree with the endpoint limits of \eqref{first-moment-map}, so $m_1$ is continuous on $\R$.
Dividing the above inequalities by $h$ for either sign of $h$ and taking the limit gives
\begin{equation}\label{energy-derivative}
\Phi'(a)=2m_1(a),\qquad a\in\R.
\end{equation}

%The circular and semicircle laws give $m_1(a)=0$ for $a\leq-1$ and $m_1(a)=a$ for $a\geq\sqrt{2}$, respectively.
%These values agree with the endpoint limits of \eqref{first-moment-map}, so $m_1$ is continuous on $\R$.
 
We rewrite \eqref{first-moment-map} in terms of $\alpha$.
Since $R\leq1$ by \eqref{def of R and a}, we obtain
\[
\begin{split}
m_1(a)
&=\frac{2R}{\pi}\biggl(
\sin\alpha+(\pi-\alpha)\cos\alpha
-\frac{R^2\sin^3\alpha}{3}
\biggr)\\
&\geq\frac{2R}{\pi}\biggl(
\sin\alpha+(\pi-\alpha)\cos\alpha
-\frac{\sin^3\alpha}{3}
\biggr) =\frac{2R}{\pi}\int_\alpha^\pi
\sin v\,\bigl(\pi-v+\sin v\cos v\bigr)\,dv
>0.
\end{split}
\]
Here the last inequality follows from
\[
\pi-v+\sin v\cos v
=2\int_v^\pi\sin^2s\,ds>0,
\qquad 0<v<\pi.
\]
Together with $m_1(a)=a$ for $a\geq\sqrt{2}$,
\eqref{energy-derivative} shows that $\Phi$ is strictly
increasing on $(-1,\infty)$.
%Since $\Phi(-1)=0$, it follows that $\Phi(a)>0$ for every $a>-1$.
\end{rem}

We now deduce Theorem~\ref{thm:energy-ldp} from the
equilibrium energy computed above.

\begin{proof}[Proof of Theorem~\ref{thm:energy-ldp}]
Define the constrained partition function by
\begin{equation}\label{def of constrained partition function}
Z_N(a):=
\int_{\C^N}
\prod_{j<k}|z_j-z_k|^2
\prod_{j=1}^N e^{-NQ_a(z_j)}\,dA(z_j).
\end{equation}
By \eqref{def of Q_a}, we have
\begin{equation}\label{energy and ratio of partitions}
\P\bigl[
\min_{1\leq j\leq N}\re z_j\geq a
\bigr]
=\frac{Z_N(a)}{Z_N},
\end{equation}
where $Z_N$ is the partition function of the complex
Ginibre ensemble in \eqref{def of Ginibre density}.

The Ginibre partition function admits an explicit
representation in terms of the Barnes $G$-function,
whose asymptotic expansion gives
\begin{equation}\label{Ginibre free energy leading}
\log Z_N=-\frac34N^2+O(N\log N);
\end{equation}
see e.g. \cite{BF25}.

More generally, the leading-order free energy of Coulomb gases is determined by the weighted logarithmic equilibrium energy; see e.g. \cite{Se26} and \cite[Proposition~11.1]{BLW15}.
See also \cite{Ch23a} for related results on hole probabilities of planar Coulomb gases.

To account for the hard-wall constraint, we may apply, for instance, \cite[Proposition~2.7]{WZ26} with $D=\{z\in\C:\re z\geq a\}$, $\beta=2$,
$W_N=V=|z|^2/2$ and unit weight. The required assumptions are satisfied; see \cite[Remark~2.3 and Lemma~2.3(a)]{WZ26}.
\begin{comment} Continuity and quadratic growth verify Assumption~A there, using \cite[Remark~2.3]{WZ26}.
Since $D$ is closed and convex with nonempty interior and $\mu_{Q_a}$ has compact support and finite logarithmic energy, \cite[Lemma~2.3(a)]{WZ26} gives the interior approximation required in Assumption~B, including for the mass on the wall.
Their energy is $I_{Q_a}/2$, while replacing Lebesgue area by $dA$ subtracts $N\log\pi$ from the logarithm of the partition function.
\end{comment}
This yields
\begin{equation}\label{free energy leading consrained}
\log Z_N(a)
=-N^2I_{Q_a}[\mu_{Q_a}]+o(N^2).
\end{equation}

Combining \eqref{energy and ratio of partitions},
\eqref{Ginibre free energy leading} and
\eqref{free energy leading consrained} with
Proposition~\ref{prop:equilibrium-energy}, we obtain
\[
\lim_{N\to\infty}\frac1{N^2}
\log\P\bigl[
\min_{1\leq j\leq N}\re z_j\geq a
\bigr]
=-I_{Q_a}[\mu_{Q_a}]+\frac34
=-\Phi(a),
\]
which proves \eqref{lower-tail-asymptotics}.
\end{proof}

\begin{comment} 
For completeness, \eqref{equilibrium-energy} also holds in the two outer regimes with the extension \eqref{def of rate function extended}.
The circular law has quadratic moment $1/2$ and Euler--Lagrange constant $1$, giving energy $3/4$.
For the semicircle measure on $x=a$, its one-dimensional equilibrium equality is
\[
2\int_{-\sqrt{2}}^{\sqrt{2}}\log\frac1{|y-v|}\frac{\sqrt{2-v^2}}{\pi}\,dv+y^2=1+\log2,\qquad |y|\leq\sqrt{2}.
\]
Thus $\ell_a=a^2+1+\log2$ and $\int|z|^2\,d\mu_{Q_a}=a^2+1/2$, which give
\[
I_{Q_a}[\mu_{Q_a}]=a^2+\frac34+\frac12\log2.
\]
The preceding probability argument applies to these measures as well, including at the two transition values.
For $a\geq\sqrt{2}$, the resulting rate agrees with \cite[Theorem~2.7 and Eq.~(2.57)]{BFMS26}: $C(a;1)=a^2+\frac12\log2$, and the prefactor $\beta/2$ equals one for the complex Ginibre ensemble.
\end{comment}

\subsection{Proofs of the corollaries} \label{subsec:corollaries}

We now prove the three corollaries stated in Section~\ref{sec:results}.
In fact, most of the required computations have already been established in the proofs of Theorems~\ref{thm:energy-ldp} and~\ref{thm:hard-wall}.

\begin{proof}[Proof of Corollary~\ref{cor:singular-support}]
The assertion follows immediately from Lemma~\ref{lem:height-properties}. %and the support description in Theorem~\ref{thm:hard-wall}.
\end{proof}

\begin{proof}[Proof of Corollary~\ref{cor:masses}]
By \eqref{def of D_a} and the change of variables
$u=\cos\theta$, we have
\[
m_{\rm bulk}
=\frac{2R}{\pi}\int_q^1Y(u)\,du
=\frac{2R}{\pi}\int_0^\alpha
Y(\cos\theta)\sin\theta\,d\theta.
\]
We evaluate this integral using the angular representation
\eqref{def of angular Y}. 
In particular, using the elementary identity
\[
\begin{split}
\int_0^\alpha
(\cos\theta-\cos\alpha)\sin\theta
\log\biggl|
\frac{\sin((\theta+\alpha)/2)}
{\sin((\theta-\alpha)/2)}
\biggr|\,d\theta 
=\frac{\sin\alpha}{2}
(\sin\alpha-\alpha\cos\alpha),
\end{split}
\]
we obtain
\[
\begin{split}
m_{\rm bulk}
&=\frac{R^2}{\pi^2}\bigl[
(2\pi-\alpha)(\alpha-\sin\alpha\cos\alpha)
-\sin\alpha(\sin\alpha-\alpha\cos\alpha)
\bigr] =\frac{\alpha-aR\sin\alpha}{\pi},
\end{split}
\]
where the last equality follows from
\eqref{def of alpha and R}.
Since $\alpha=\arccos q$ and $\mu_{Q_a}$ has total
mass one, this proves \eqref{def of component masses explicit}.
\end{proof}

\begin{proof}[Proof of Corollary~\ref{cor:tangential-contact}]
Write $h=x-a>0$ along the upper free boundary, so that \eqref{bulk-boundary} gives $y=Y(q+h/R)$.
Expanding \eqref{def of Y} at $u=q$, we obtain
\begin{equation}\label{contact-height-expansion}
y_c-Y\Bigl(q+\frac hR\Bigr)=\frac h\pi\biggl[\log\frac{2R(1-q^2)}h+\frac{(2\pi-\alpha)q}{\sqrt{1-q^2}}\biggr]+O(h^2),\qquad h\downarrow0.
\end{equation}
Moreover, by \eqref{height-derivative}, we have 
\begin{equation}\label{contact-slope-expansion}
\frac1R Y'\Bigl(q+\frac hR\Bigr)=-\frac1\pi\log\frac1h+O(1).
\end{equation}
Writing $s=y_c-y$ and inverting \eqref{contact-height-expansion}, we obtain $h\sim\pi s/\log(1/s)$.
Thus the unit tangent to the free boundary, directed away from $a+iy_c$, tends to $(0,-1)$.
The wall segment bounding $D_a$ has the same direction at this point, so the interior contact angle is zero.
Moreover, \eqref{contact-slope-expansion} shows that the angle between the tangent line and the wall is asymptotic to $\pi/\log(1/h)$.
%{\color{red}The angle with the wall is $\arctan((ds/dh)^{-1})\sim\pi/\log(1/h)$. The statements at $a-iy_c$ follow by reflection.}
%Reflection in the real axis proves the assertion at $a-iy_c$. 
%The first expansion also gives $h\sim\pi(y_c-y)/\log(1/(y_c-y))$, while the second shows that the angle between the tangent line and the wall is asymptotic to $\pi/\log(1/h)$.
%These are the logarithmic contact laws described after the corollary.
\end{proof}

\subsection*{Acknowledgements}
The author was supported by the National Research Foundation of Korea Grants (RS-2025-00516909, RS-2026-25607520 and RS-2026-25518141).

The problem addressed in this paper has been the subject
of discussions with several colleagues on various occasions.
The author would like to thank Seung-Yeop Lee and Meng Yang
for discussions in Seoul in May 2025, and Peter J.~Forrester,
Satya N.~Majumdar and Gr\'egory Schehr for discussions
in Creswick in August 2025.
Special thanks go to Aron Wennman and Alon Nishry for
suggesting regularisation as a possible approach to the
problem, an idea that Wennman shared with the author
during a visit to Venice in April 2025.
The author also thanks Yan V.~Fyodorov and Sylvia Serfaty
for their interest in this work.

\subsection*{AI use disclosure}
The author declares that the main mathematical arguments and key ideas were developed independently of AI.
During the preparation of this manuscript, the author used generative AI tools (GPT-6 Astra) for language polishing, editorial revision, discussions of mathematical arguments and verification of calculations.
In particular, these interactions helped simplify and shorten one of the proofs, as explained in Remark~\ref{Rem_comparison method}.
AI tools were also used in the Lean formalisation of the mathematical results, as described below.

\subsection*{Lean formalisation}
The main results of this paper, together with their supporting
propositions, lemmas and corollaries, as well as the mathematical
results stated in the remarks, have been formalised in Lean 4
using Mathlib.
The formalisation was carried out with the assistance of
OpenAI's Codex, following Scott Armstrong's Lean AutoFormalization skills.
All formalised results have been verified without additional unproved mathematical assumptions beyond the standard axioms of Lean.
The source code, together with a correspondence between the mathematical statements in the paper and their Lean counterparts and instructions for reproducing the verification, is available at 
\url{https://github.com/sungsoobyun/ConstrainedGinibre}. 
%\begin{center}
%\url{https://github.com/sungsoobyun/ConstrainedGinibre}.
%\end{center}

%%%%%%%%%%bibliography%%%%%%%%%%%%%%%%%%%%%%%%%%%%%%%%%%%
\bibliographystyle{abbrv}
\bibliographystyle{abbrv}

\end{document}